\documentclass[11pt,reqno,a4paper]{amsart}

\usepackage[a4paper,margin=1in]{geometry}
\usepackage{amsmath,amssymb,mathtools,bm}
\usepackage{amsthm}
\usepackage{graphicx}
\usepackage{booktabs}
\usepackage{placeins}
\usepackage{float}
\usepackage{microtype}
\usepackage[hidelinks]{hyperref}
\usepackage[nameinlink,noabbrev]{cleveref}
\usepackage{enumitem}

\graphicspath{{figures/}}
\allowdisplaybreaks
\numberwithin{equation}{section}

\newtheorem{theorem}{Theorem}[section]
\newtheorem{proposition}[theorem]{Proposition}
\newtheorem{corollary}[theorem]{Corollary}
\newtheorem{lemma}[theorem]{Lemma}
\newtheorem{example}[theorem]{Example}
\theoremstyle{definition}

\theoremstyle{remark}

\newcommand{\R}{\mathbb R}
\newcommand{\C}{\mathbb C}
\newcommand{\E}{\mathbb E}
\newcommand{\PP}{\mathbb P}
\newcommand{\cS}{\mathcal S}

\newcommand{\range}{\operatorname{range}}
\newcommand{\rank}{\operatorname{rank}}
\def\spec{\Lambda}

\newcommand{\diag}{\operatorname{diag}}

\newcommand{\Span}{\operatorname{span}}

\newcommand{\dd}{\,\mathrm d}
\newcommand{\RN}{\mathcal{N}_{\mathbb{R}}}
\newcommand{\CN}{\mathcal{N}_{\mathbb{C}}}
\newcommand{\CNp}{\mathcal{N}_{\mathbb{C},p}}
\newcommand{\CNk}{\mathcal{N}_{\mathbb{C},k}}
\newcommand{\CStudent}[1]{\mathrm{Student}_{\C,#1}}

\newcommand{\CWp}{\mathcal{W}_{\mathbb{C},p}}
\def\GammaCp{\Gamma_{\C,p}}

\title{Ritz-Value Perturbations under Gaussian Sketching}

\author{Yi Zhou%
\and
Fran\c{c}oise Tisseur%
}
\address{Department of Mathematics, University of Manchester, Manchester, UK}
\date{}

\subjclass[2020]{65F15, 15A18, 65F50, 60B20}
\keywords{Rayleigh--Ritz method, randomized numerical linear algebra, Gaussian sketching, Student distribution, eigenvalue perturbation, Krylov methods}

\begin{document}

\begin{abstract}
We analyse the effect of random sketching on the Rayleigh–Ritz procedure,
taking the ordinary Ritz values as the reference.
We express the perturbation of the projected matrix in terms of the
residual matrix and the sketch. For a complex Gaussian sketch, we derive
an exact finite-sample distribution for the first-order perturbation of
a simple Ritz value. For a real Gaussian sketch, we obtain a Student law
when the matrix, the subspace basis and the Ritz value are real.
These laws make explicit the dependence on the Ritz residual norm,
eigenvalue conditioning and sketch dimension.
We construct a family of Hermitian
matrices for which preserving the quadratic accuracy of a Ritz value with
prescribed probability requires oversampling of order $r_i^{-2}$ as the Ritz
residual norm $r_i$ tends to zero. For this family we determine the limiting
probability that the Ritz-value perturbation is no larger than the Ritz-value
error.
We apply the analysis to randomized Arnoldi. For Hermitian matrices
and complex Gaussian sketches, we exploit the rank-one perturbation
of the projected matrix to give lower bounds for the probability
that a disk centred at a simple Ritz value contains exactly one
sketched Ritz value.
Numerical experiments illustrate the perturbation estimates and their
implications for Ritz-value accuracy.
\end{abstract}

\maketitle
\section{Introduction}\label{sec.intro}
Let $A\in\C^{n\times n}$ and let $\cS=\range(Q)$, where $Q\in\C^{n\times k}$ has orthonormal
columns.
The Rayleigh--Ritz procedure seeks an approximate eigenpair $(\theta,u)$ with $u\in\cS$ such that the
residual $Au-\theta u$ is orthogonal to $\cS$.
Writing $u=Qx$, this condition gives
$$
B x = \theta x, \qquad B=Q^*AQ\in\C^{k\times k}.
$$
The eigenvalues of $B$ are the Ritz values
and the corresponding vectors $Qx$ are the Ritz vectors~\cite{parl98,saad11,stew:MA2}.
The randomized Rayleigh--Ritz procedure replaces the Galerkin condition
$ AQx-\theta Qx$ is orthogonal to $\cS$ by
$\Theta(AQx-\theta Qx)$ is orthogonal to $\range(\Theta Q)$,
where
$\Theta\in\C^{s\times n}$ with $s\ge k$ is
a sketching matrix such that $\Theta Q$ has full column rank~\cite{natr24}.
This orthogonality condition is equivalent to
$$
B_\Theta x=\theta x, \qquad B_\Theta= (\Theta Q)^\dagger\Theta A Q.
$$

Shao~\cite{shao26} analysed the convergence of a randomized
Rayleigh--Ritz procedure as the prescribed subspace approaches a
desired eigenvector. For the standard linear eigenvalue problem,
the Ritz values computed in step~2 of Shao's Algorithm~1, before
refinement, coincide in distribution with the eigenvalues of
$B_\Theta$ for a complex Gaussian sketch with $s=k$.
Indeed, $\Theta Q$ is then nonsingular almost
surely, so $B_\Theta=(\Theta Q)^{-1}\Theta AQ$ and both procedures give
the generalized eigenvalue problem $\Theta AQx=\theta\,\Theta Qx$.
We take the Ritz values on the
same subspace as the reference and study how their perturbations depend on
the oversampling $s-k$.
For this, we consider the residual matrix
$$
R:=AQ-QB=(I-QQ^*)AQ.
$$
Since $Q^*R=0$, we let $Q_\perp\in\C^{n\times p}$ have orthonormal columns spanning $\range(R)$, where $p=\rank(R)\le k$.
When $A$ and $Q$ are real, $R$ is real and we choose $Q_\perp$ real.
Then $Q^*Q_\perp=0$ and
\begin{equation}\label{eq:orthogonal_split}
    R=Q_\perp C, \qquad C = Q_\perp^*AQ\in\C^{p\times k}.
\end{equation}
Because $\Theta Q$ has full column rank, applying
$(\Theta Q)^\dagger\Theta$ to $AQ=QB+Q_\perp C$ gives
\begin{equation} \label{eq:intro_factorization}
    B_\Theta-B=D_\Theta C,\qquad
    D_\Theta=(\Theta Q)^\dagger\Theta Q_\perp.
\end{equation}
This shows that the perturbation introduced by sketching depends on the
Rayleigh--Ritz residual $R$ (through $C$).
In particular, $B_\Theta=B$ whenever $\range(Q)$ is
invariant under $A$ since, in this case, $R=0$.

The $2$-norm absolute condition number of a simple Ritz value $\theta_i$ of $B$,
with corresponding right and left eigenvectors $x_i$ and $y_i$ normalized so that
\begin{equation}\label{eq:eigenvector_normalization}
Bx_i=\theta_i x_i,
\qquad
y_i^*B=\theta_i y_i^*,
\qquad
\|x_i\|_2=1,
\qquad
y_i^*x_i=1,
\end{equation}
is given by
\begin{equation}\label{eq:eigenvalue_condition}
\kappa(\theta_i)
=\frac{\|x_i\|_2\|y_i\|_2}{|y_i^*x_i|}
=\|y_i\|_2,
\end{equation}
and the first-order
Ritz-value perturbation is~\cite[Sec.~1.3.2]{stew:MA2}
\begin{equation}\label{eq:h_i}
    h_i=y_i^*(B_\Theta-B)x_i=y_i^*D_\Theta Cx_i.
\end{equation}
When the sketch $\Theta$ satisfies
\begin{equation}\label{eq:OSE}
(1-\varepsilon)\|z\|_2^2
\le \|\Theta z\|_2^2
\le (1+\varepsilon)\|z\|_2^2,
\qquad z\in\operatorname{range}[Q,Q_\perp],
\end{equation}
for some $0\le\varepsilon<1$, then we can show that
\[
|h_i|\le
\frac{\varepsilon}{\sqrt{1-\varepsilon^2}}\,
\kappa(\theta_i)\,\|Rx_i\|_2,
\]
where $\kappa(\theta_i)$ is the condition number of $\theta_i$
and $Rx_i=AQx_i-\theta_iQx_i$; see Appendix~\ref{app.ose}.
This is a deterministic bound that
identifies the dependence on the Ritz residual norm  and
eigenvalue conditioning, and expresses the effect of the sketch through the
distortion parameter $\varepsilon$.
The latter generally depends on the entire subspace
$\range[Q,Q_\perp]$ rather than on
the particular Ritz pair $(\theta_i,Qx_i)$
and hence may be pessimistic.

For a complex Gaussian sketch, the Ritz residual norm, the condition
number of $\theta_i$ and the sketch dimension determine the distribution
of $h_i$. The same holds for a real Gaussian sketch when $A$, $Q$ and
$\theta_i$ are real. In both cases we obtain an exact expression for
the probability that $|h_i|$ exceeds a prescribed tolerance, without
first bounding $\varepsilon$. As observed by Martinsson and Tropp
\cite[Remark 8.2]{matr20}, Gaussian embeddings are particularly well
suited to analysis, and their behaviour can provide insight into other
sketching methods.

We also show that, as the sketch dimension increases, $h_i$
approximates the corresponding Ritz-value perturbation to within
a term of second order in $\|B_\Theta-B\|_2$. For real $A$ and $Q$
and a real Gaussian sketch, this approximation also holds for a
nonreal simple Ritz value.

For Hermitian problems, the error in an ordinary Ritz value can be quadratic in
its residual norm, whereas the first-order Ritz-value perturbation introduced by Gaussian
sketching is proportional to the residual norm. We show that preserving
quadratic Ritz-value accuracy can require the oversampling to grow
proportionally to the inverse square of the residual norm. An explicit family of
Hermitian problems establishes that this dependence is sharp, and a further
analysis shows how the other Ritz residuals affect the asymptotic behaviour of
the sketched Ritz values.

We then apply the analysis to randomized Arnoldi. The randomized Arnoldi
Hessenberg matrix is similar to the sketched projected matrix associated with
the corresponding Krylov subspace, which differs from the ordinary Arnoldi
projected matrix by a rank-one perturbation~\cite{ckn24}.
For a complex Gaussian sketch, we determine how large the sketch
dimension must be at a given Arnoldi step for the first-order
perturbation of a simple Ritz value $\theta_i$ to satisfy a prescribed
tolerance with probability at least $1-\alpha$. When $A$ is Hermitian,
we also give two lower bounds for the probability that exactly one
sketched Ritz value lies within a prescribed distance of $\theta_i$.

The remainder of the paper is organized as follows. Section ~\ref{sec.gaussian}
analyses Ritz-value perturbations under Gaussian sketching, including the sketch
dimension required to preserve quadratic accuracy for Hermitian problems.
Section 3 applies the results to randomized Arnoldi.
Section~4 presents the numerical experiments. Section~5 gives our
conclusions.

\section{Sketching and Ritz-value perturbations}\label{sec.gaussian}

We determine the distribution of $a^*D_\Theta b$ for fixed vectors $a$ and $b$ under Gaussian sketching $\Theta$, where $D_\Theta$ is
the $k\times p$ matrix in~\eqref{eq:intro_factorization}.
Applying this result to the first-order Ritz-value
perturbation $h_i$ defined in \eqref{eq:h_i} gives its distribution in terms of
the Ritz residual norm, eigenvalue conditioning, and sketch dimension. We then
examine how accurately $h_i$ approximates the actual Ritz-value perturbation
and, for Hermitian problems, the sketch dimension required to preserve quadratic
Ritz-value accuracy.

\subsection{Gaussian sketches} \label{sec:gaussian_sketches}
The vector $D_\Theta b$ has a least-squares interpretation.
Indeed, for $b\in\C^p$, the solution of
\[
\min_{z\in\C^k}\|Qz-Q_\perp b\|_2
\]
is zero, since $Q^*Q_\perp=0$, whereas the solution of the
corresponding sketched problem
\[
\min_{z\in\C^k}\|\Theta(Qz-Q_\perp b)\|_2
\]
is $z=(\Theta Q)^\dagger\Theta Q_\perp b=D_\Theta b$,
provided that $\Theta Q$ has full column rank.
Thus $D_\Theta b$ is the error in the least-squares solution
introduced by sketching.

We consider the complex Gaussian sketch
\begin{equation}
\Theta=\frac{1}{\sqrt{s}}G,
\qquad G\in\C^{s\times n},
\qquad G_{ij}\overset{\rm iid}{\sim}\CN(0,1),
\qquad s\ge k,
\label{eq:complex_gaussian_sketch}
\end{equation}
and its real counterpart
\begin{equation}
\Theta=\frac{1}{\sqrt{s}}G,
\qquad G\in\R^{s\times n},
\qquad G_{ij}\overset{\rm iid}{\sim}\RN(0,1),
\qquad s\ge k.
\label{eq:gaussian_sketch}
\end{equation}
For fixed orthonormal $Q$, the matrix $\Theta Q$ has full column
rank almost surely in either case. The following proposition
gives the exact distribution of the scalar sketch coupling
$a^*D_\Theta b$ for fixed nonzero vectors $a$ and $b$.
\begin{proposition}\label[proposition]{prop:gaussian_scalar}
Let $Q\in\C^{n\times k}$ and $Q_\perp\in\C^{n\times p}$,
where $k,p\ge 1$ and $k+p\le n$, be fixed matrices satisfying
\[
Q^*Q=I_k,\qquad Q_\perp^*Q_\perp=I_p,\qquad Q^*Q_\perp=0.
\]
Let $s\ge k$ be an integer and let $\Theta$ be a Gaussian
sketch, independent of $Q$ and $Q_\perp$. Define
\[
D_\Theta=(\Theta Q)^\dagger\Theta Q_\perp\in\C^{k\times p}.
\]
\begin{enumerate}[label=(\roman*)]
\item For the complex Gaussian sketch $\Theta\in\C^{s\times n}$
in \eqref{eq:complex_gaussian_sketch}, if $a\in\C^k$ and
$b\in\C^p$ are nonzero, then
\begin{equation}
(s-k+1)\frac{|a^*D_\Theta b|^2}{\|a\|_2^2\|b\|_2^2}
\sim F_{2,\,2(s-k+1)}.
\label{eq:complex_F}
\end{equation}
\item If $Q$ and $Q_\perp$ are real, then for the real
Gaussian sketch $\Theta\in\R^{s\times n}$ in
\eqref{eq:gaussian_sketch}, and nonzero $a\in\R^k$ and
$b\in\R^p$,
\begin{equation}
\frac{\sqrt{s-k+1}\,a^TD_\Theta b}{\|a\|_2\|b\|_2}
\sim t_{s-k+1}.
\label{eq:real_student}
\end{equation}
\end{enumerate}
Here $F_{d_1,d_2}$ denotes the $F$-distribution with $d_1$
and $d_2$ degrees of freedom, and $t_\nu$ denotes the Student
distribution with $\nu$ degrees of freedom.
\end{proposition}
\begin{proof}
For the complex Gaussian sketch, the complex analogue of the
Gaussian sketched least-squares distribution is proved in
Appendix~\ref{app:complex_gaussian}. Taking $X=Q$ and
$y=Q_\perp b$ in \Cref{thm:complex_complete_sketch} gives
\begin{equation}
D_\Theta b
\sim
\CStudent{k}\left(
0,\frac{\|b\|_2^2}{s-k+1}I_k,s-k+1
\right),
\label{eq:D_complex_student}
\end{equation}
since $\beta_F=0$, $X^*X=I_k$, and $\|r_F\|_2=\|b\|_2$.
By \eqref{eq:complex_student_representation} with $\nu=s-k+1$,
\[
D_\Theta b
\overset{d}{=}
\sqrt{\frac{s-k+1}{V}}\,Lw,
\qquad
LL^*=\frac{\|b\|_2^2}{s-k+1}I_k,
\]
where $w\sim\CNk(0,I_k)$,
$V\sim\operatorname{Gamma}(s-k+1,1)$, and $w$ and $V$
are independent. Hence, for $a\in\C^k$,
\[
a^*D_\Theta b
\overset{d}{=}
\sqrt{\frac{s-k+1}{V}}\,a^*Lw,
\qquad
a^*Lw\sim\CN\left(
0,\frac{\|a\|_2^2\|b\|_2^2}{s-k+1}
\right).
\]
Thus
\[
a^*D_\Theta b
\overset{d}{=}
\frac{\|a\|_2\|b\|_2}{\sqrt V}\,\xi,
\qquad \xi\sim\CN(0,1),
\]
where $\xi$ and $V$ are independent. Since
$2|\xi|^2\sim\chi_2^2$ and
$2V\sim\chi_{2(s-k+1)}^2$, \eqref{eq:complex_F} follows.

For the real Gaussian sketch, applying
\cite[Thm.~1]{aar21} with $X=Q$ and $y=Q_\perp b$ gives
\[
D_\Theta b
\sim
\operatorname{Student}_k\left(
0,\frac{\|b\|_2^2}{s-k+1}I_k,s-k+1
\right).
\]
Premultiplication by $a^T$ gives a Student random variable
with $s-k+1$ degrees of freedom and scale
$\|a\|_2\|b\|_2/\sqrt{s-k+1}$, and \eqref{eq:real_student} follows.
\end{proof}

We now apply \Cref{prop:gaussian_scalar} to a simple Ritz value.

\begin{corollary}\label{cor:ritz_gaussian}
Let $A\in\C^{n\times n}$ and $Q\in\C^{n\times k}$ satisfy $Q^*Q=I_k$.
Let $\theta_i$ be a simple eigenvalue of the projected matrix $B=Q^*AQ$
with right and left eigenvectors $x_i$ and $y_i$ normalized as in
\eqref{eq:eigenvector_normalization}. Denote its condition number by
$\kappa(\theta_i)$ and its Ritz residual norm by
\begin{equation}\label{eq:ritz_residual}
r_i:=\|AQx_i-\theta_iQx_i\|_2=\|Rx_i\|_2=\|Cx_i\|_2.
\end{equation}
Assume that $r_i>0$. Let $\Theta$ be an $s\times n$ sketch matrix with
$s\ge k$, and define the sketched projected matrix
$B_\Theta= (\Theta Q)^\dagger\Theta A Q$.
Let $h_i=y_i^*(B_\Theta-B)x_i$ be the first-order Ritz-value perturbation.
\begin{enumerate}[label=(\roman*)]
\item For the complex Gaussian sketch $\Theta$ in
\eqref{eq:complex_gaussian_sketch},
\begin{equation}
(s-k+1)
\frac{|h_i|^2}
     {\kappa(\theta_i)^2r_i^2}
\sim
F_{2,\,2(s-k+1)}.
\label{eq:ritz_complex}
\end{equation}

\item If $A$, $Q$, and $\theta_i$ are real, choose $x_i$ and $y_i$ real.
Then for the real Gaussian sketch $\Theta$ in~\eqref{eq:gaussian_sketch},
\begin{equation}
\frac{\sqrt{s-k+1}\,h_i}
     {\kappa(\theta_i)r_i}
\sim t_{s-k+1}.
\label{eq:ritz_real}
\end{equation}
\end{enumerate}
\end{corollary}

\begin{proof}
Apply \Cref{prop:gaussian_scalar} with $a=y_i$ and $b=Cx_i$,
and use \eqref{eq:eigenvalue_condition} and
\eqref{eq:ritz_residual}.
\end{proof}

\subsection{Perturbation of a simple Ritz value}
\label{sec:ritz_value_perturbation}
We now relate the first-order Ritz-value perturbation $h_i$ to an eigenvalue
of $B_\Theta$ near $\theta_i$.
Here and below, $X_s=O_p(a_s)$ means that $X_s/a_s$ is bounded
in probability.

\begin{theorem}\label{thm:ritz_perturbation}
Let $A\in\C^{n\times n}$ and $Q\in\C^{n\times k}$ satisfy
$Q^*Q=I_k$, and let $\theta_i$ be a simple eigenvalue of
$B=Q^*AQ$, with eigenvectors normalized as in
\eqref{eq:eigenvector_normalization}.
Let $h_i$ be the first-order Ritz-value perturbation
defined in \eqref{eq:h_i}.
Suppose that $\Theta\in\C^{s\times n}$ is the complex
Gaussian sketch in \eqref{eq:complex_gaussian_sketch},
or, when $A$ and $Q$ are real, that
$\Theta\in\R^{s\times n}$ is the real Gaussian sketch
in \eqref{eq:gaussian_sketch}.
Let $\mathcal D$ be an open disk centred at $\theta_i$ whose closure
contains no other eigenvalue of $B$. As $s\to\infty$, with $s\ge k$,
the sketched projected matrix $B_\Theta=(\Theta Q)^\dagger\Theta A Q$ has, with
probability tending to one, a unique eigenvalue
$\widehat\theta_i$ in $\mathcal D$, and
\begin{equation} \label{eq:paired_expansion}
\widehat\theta_i-\theta_i
=h_i+O_p(s^{-1}).
\end{equation}
\end{theorem}
\begin{proof}
If $R=0$, then $B_\Theta=B$ almost surely and the result follows
with $h_i=0$. Suppose that $R\ne0$.
Since $\theta_i$ is a simple eigenvalue of $B$, standard
eigenvalue perturbation theory gives, for
$\|B_\Theta-B\|_2$ sufficiently small, a unique eigenvalue
$\widehat\theta_i$ of $B_\Theta$ in $\mathcal D$ satisfying
\begin{equation}
\widehat\theta_i-\theta_i
=
y_i^*(B_\Theta-B)x_i
+
O(\|B_\Theta-B\|_2^2).
\label{eq:simple_eigenvalue_expansion}
\end{equation}
By~\eqref{eq:intro_factorization},
$B_\Theta-B=D_\Theta C$ with $C$ fixed.
\Cref{prop:gaussian_scalar} with $a=e_j$ and $b=e_\ell$ gives
\[
(D_\Theta)_{j\ell}=O_p(s^{-1/2}),
\qquad
1\le j\le k,\quad 1\le\ell\le p=\rank(AQ-QB),
\]
so that
$\|B_\Theta-B\|_2\le\|D_\Theta\|_2\|C\|_2\le \|D_\Theta\|_F
\|C\|_2=O_p(s^{-1/2})$, where $C$ is fixed.
Hence $B_\Theta-B\to0$ in probability, so
\eqref{eq:simple_eigenvalue_expansion} applies with probability
tending to one. Together with \eqref{eq:h_i}, this gives
\eqref{eq:paired_expansion}.
\end{proof}
Thus $h_i$ gives the leading term in the perturbation of the
corresponding Ritz value as $s\to\infty$. We next consider the
Hermitian case, where the ordinary Ritz-value error can be
quadratic in the Ritz residual.
\subsection{Sketch dimension for Hermitian problems}
\label{sec:quadratic_accuracy}

Assume that $A$ is Hermitian, and let $\theta_i$ be a simple Ritz value
with nonzero Ritz residual norm $r_i$. Suppose that $a<\theta_i<b$ and that
$(a,b)$ contains exactly one eigenvalue $\lambda_i$ of $A$.
The Kato--Temple theorem~\cite[Thm.~3.8]{saad11} gives
\[
|\theta_i-\lambda_i|\le \chi r_i^2,
\qquad
\chi=\frac{1}{\min\{\theta_i-a,\,b-\theta_i\}}.
\]
Haas and Nakatsukasa~\cite[Thm.~1]{hana26} give a bound of the same
form that also takes account of the residual norms of the other Ritz pairs.
Given $\chi>0$ and $0<\alpha<1$, we ask how large the sketch dimension $s$
must be for
\[
\PP\{|h_i|\le \chi r_i^2\}\ge 1-\alpha.
\]

\begin{theorem}\label{thm:quadratic_threshold}
Let $A=A^*\in\C^{n\times n}$ and let $Q\in\C^{n\times k}$ satisfy
$Q^*Q=I_k$. Let $\theta_i$ be a simple eigenvalue of $B=Q^*AQ$ with
unit eigenvector $x_i$, and suppose that its Ritz residual norm
$r_i=\|AQx_i-\theta_iQx_i\|_2$ is nonzero.
Let $h_i=x_i^*(B_\Theta-B)x_i$ be the first-order Ritz-value perturbation.
Let $\chi>0$, $0<\alpha<1$, and let $s\ge k$ be an integer.
\begin{enumerate}[label=(\roman*)]
\item For the complex Gaussian sketch $\Theta$ in
\eqref{eq:complex_gaussian_sketch},
\begin{equation}\label{eq:quadratic_threshold}
\PP\{|h_i|\le \chi r_i^2\}\ge 1-\alpha
\quad\Longleftrightarrow\quad
s-k+1\ge\frac{\log(1/\alpha)}{\log(1+\chi^2r_i^2)}.
\end{equation}
\item If $A$ and $Q$ are real, then for the real Gaussian sketch
$\Theta$ in \eqref{eq:gaussian_sketch},
\begin{equation}
\PP\{|h_i|\le \chi r_i^2\}\ge 1-\alpha
\quad\Longleftrightarrow\quad
\sqrt{s-k+1}\,\chi r_i\ge t_{s-k+1,\,1-\alpha/2},
\end{equation}
where $t_{s-k+1,\,1-\alpha/2}$ is the $(1-\alpha/2)$-quantile of
the Student distribution with $s-k+1$ degrees of freedom.
\end{enumerate}
\end{theorem}

\begin{proof}
Set $\nu=s-k+1$. Since $B$ is Hermitian, $\kappa(\theta_i)=1$.
For the complex Gaussian sketch, \Cref{cor:ritz_gaussian}\,(i) gives
\[
\nu\,\frac{|h_i|^2}{r_i^2}\sim F_{2,2\nu}.
\]
The survival function of $F_{2,2\nu}$ at $x\ge0$ is
$(1+x/\nu)^{-\nu}$. Taking $x=\nu \chi^2r_i^2$ gives
\[
\PP\{|h_i|>\chi r_i^2\}=(1+\chi^2r_i^2)^{-\nu}.
\]
This probability is at most $\alpha$ if and only if
$\nu\log(1+\chi^2r_i^2)\ge\log(1/\alpha)$, proving~(i).

For the real Gaussian sketch, \Cref{cor:ritz_gaussian}\,(ii) gives
$\sqrt{\nu}\,h_i/r_i\sim t_\nu$. By symmetry and continuity of the
Student distribution,
\[
\PP\{|h_i|\le \chi r_i^2\}\ge1-\alpha
\quad\Longleftrightarrow\quad
\sqrt{\nu}\,\chi r_i\ge t_{\nu,\,1-\alpha/2},
\]
which proves~(ii).
\end{proof}

Let us consider the following family of Hermitian arrowhead matrices.
Let $1\le i\le k<n$ and set
\begin{equation}\label{eq:arrowhead_family}
 A(\rho)=
 \begin{bmatrix}\Delta&a(\rho)\\a(\rho)^*&\mu\end{bmatrix},
\end{equation}
with
$\Delta\in\R^{(n-1)\times (n-1)}$ diagonal and $\mu\in\R$.
For fixed $\Delta$ and $\mu$, we vary only the $i$th entry
$a_i=\rho\in\R$ of $a(\rho)\in\C^{n-1}$.

Let $Q=[e_1,\ldots,e_k]$, where $e_j$ is the $j$th column of $I_n$. The
projected matrix is $B=\diag(\theta_1,\ldots,\theta_k)$, where
$\theta_j=\Delta_{jj}$. Since $A(\rho)e_j-\theta_j e_j=\overline{a_j}e_n$ for $1\le
j\le k$, the Ritz residual norms are $r_j=|a_j|$ and in particular $r_i=|\rho|$.
Thus, when $\Theta Q$ has full column rank,
\begin{equation}\label{eq:arrowhead_sketch}
 B_\Theta=B+d[\,\overline{a_1},\ldots,\overline{a_k}\,],
 \qquad d=(\Theta Q)^\dagger\Theta e_n .
\end{equation}

In the following example, we determine the smallest sketch dimension $s$ for
which the Ritz-value perturbation $|\widehat\theta_i-\theta_i|$ is no larger
than the ordinary Ritz-value error $|\theta_i-\lambda_i(\rho)|$ with probability
at least $1-\alpha$. For fixed $0<\alpha<1$, the corresponding number of
additional sketch rows $s-k$ grows in proportion to $r_i^{-2}$ as $r_i\to0$.

\Crefname{example}{Example}{Examples}
\begin{example}\label[example]{prop:sharp_model}
In \eqref{eq:arrowhead_family}, take $n=k+1$ and $a(\rho)=\rho e_i$
with $\rho>0$. Assume that
$\theta_i\ne\theta_j$ for $j\ne i$ and $\psi=\mu-\theta_i>0$.
Here $r_i=\rho$, and all the other Ritz pairs are exact.
The eigenvalue $\lambda_i(\rho)$ of $A(\rho)$ that converges to
$\theta_i$ as $\rho\to0$ is the smaller eigenvalue of
$\left[\begin{smallmatrix}\theta_i&\rho\\ \rho&\mu\end{smallmatrix}\right]$.
Hence
\[
\theta_i-\lambda_i(\rho)
=\frac{2r_i^2}{\psi+\sqrt{\psi^2+4r_i^2}}
\sim \frac{r_i^2}{\psi},
\qquad r_i\to0.
\]
This quadratic dependence on $r_i$ also appears in the sharpness
result of Haas and Nakatsukasa~\cite[Sec.~3.1]{hana26}.

For the real Gaussian sketch~\eqref{eq:gaussian_sketch},
\eqref{eq:arrowhead_sketch} gives $B_\Theta=B+\rho d e_i^T$,
so $B_\Theta e_j=\theta_j e_j$
for $j\ne i$. Taking the trace of $B_\Theta$ gives the remaining eigenvalue
$\widehat\theta_i=\theta_i+\rho d_i$. In particular,
$\widehat\theta_i-\theta_i=h_i$.

For $0<\alpha<1$, let $s_\alpha(r_i)$ be the smallest integer
$s\ge k$ for which
\[
\PP\{|\widehat\theta_i-\theta_i|\le\theta_i-\lambda_i(\rho)\}
\ge 1-\alpha.
\]
By \Cref{thm:quadratic_threshold}\,(ii), with
$\chi=(\theta_i-\lambda_i(\rho))/r_i^2$, this probability condition is
equivalent to
\begin{equation}\label{eq:sharp_exact_threshold}
r_i\sqrt{s-k+1}\ge
\frac{1}{2}\,
t_{s-k+1,\,1-\alpha/2}%
\left(\psi+\sqrt{\psi^2+4r_i^2}\right).
\end{equation}
Let $p=1-\alpha/2$ and set
$\tau=\frac{1}{2}\left(\psi+\sqrt{\psi^2+4r_i^2}\right)$.
For each fixed $s\ge k$, the left-hand side of
\eqref{eq:sharp_exact_threshold} tends to zero as $r_i\to0$, while
the right-hand side tends to $\psi\,t_{s-k+1,p}>0$. Thus, for any
integer $S\ge k$, all the choices $s=k,\ldots,S$ fail the condition
for sufficiently small $r_i$. Hence $s_\alpha(r_i)\to\infty$.

Now write $m=s_\alpha(r_i)-k$. For sufficiently small $r_i$, we have
$m\ge1$. By the minimality of $s_\alpha(r_i)$, condition
\eqref{eq:sharp_exact_threshold} holds at $s=k+m$ and fails at
$s=k+m-1$, so
\[
 r_i\sqrt{m+1}\ge\tau\,t_{m+1,p},
 \qquad
 r_i\sqrt{m}<\tau\,t_{m,p}.
\]
Squaring gives
\[
 \tau^2t_{m+1,p}^2-r_i^2
 \le r_i^2m
 < \tau^2t_{m,p}^2.
\]
As $r_i\to0$, we have $\tau\to\psi$ and $m\to\infty$. Both Student
quantiles therefore tend to $z_p$, the $p$-quantile of the standard
normal distribution. It follows that $r_i^2m\to\psi^2z_p^2$, or
equivalently,
\begin{equation}\label{eq:sharp_leading_constant}
 s_\alpha(r_i)-k
 \sim z_{1-\alpha/2}^{\,2}\frac{\psi^2}{r_i^2},
 \qquad r_i\to0.
\end{equation}
\end{example}

In \Cref{prop:sharp_model}, all Ritz residuals except the $i$th vanish.
We now examine how the other Ritz residuals affect the required sketch
dimension when they are held fixed as $r_i\to0$.

In \eqref{eq:arrowhead_family}, take $n=k+1$, so that
$B=\Delta=\diag(\theta_1,\ldots,\theta_k)$. Assume that $\theta_i$
is simple and that $a_i=\rho>0$. Then $r_i=\rho$, while
$r_j=|a_j|$ for $j\ne i$. Let $\widetilde B$ be obtained by deleting
row and column $i$ of $B$, and let $c$ be obtained by deleting
entry $i$ of $a(\rho)$. Moving $\theta_i$ to the first position
and retaining the order of the remaining Ritz values gives
\begin{equation}\label{eq:nonzero_residual_model}
 B=\diag(\theta_i,\widetilde B),\qquad
 a(\rho)=\begin{bmatrix}\rho\\c\end{bmatrix}.
\end{equation}
The Ritz-value error in the following proposition depends on the other
Ritz residuals and Ritz values through the scalar
\[
 \psi_i=\mu-\theta_i+c^*(\theta_i I-\widetilde B)^{-1}c
       =\mu-\theta_i+\sum_{\substack{1\le j\le k\\j\ne i}}
          \frac{r_j^2}{\theta_i-\theta_j}.
\]
Let $s=s(\rho)$ be a deterministic sketch dimension and set
$\nu=s-k+1$.

The following proposition gives the limiting probability that the Ritz-value
perturbation is no larger than the Ritz-value error for the arrowhead
family \eqref{eq:arrowhead_family} with the choices
\eqref{eq:nonzero_residual_model}.
\begin{proposition}\label[proposition]{thm:nonzero_residual_scaling}
For the arrowhead matrix $A(\rho)$ in \eqref{eq:arrowhead_family} with
$n=k+1$ and the choices \eqref{eq:nonzero_residual_model}, suppose that $\psi_i>0$,
and $\nu=s(\rho)-k+1\to\infty$ as $\rho\downarrow0$.
For the complex Gaussian sketch
\eqref{eq:complex_gaussian_sketch}, and, when $A(\rho)$ and $Q$
are real, for the real Gaussian sketch \eqref{eq:gaussian_sketch},
with probability tending to one $B_\Theta$ has a unique eigenvalue
$\widehat\theta_i$ near $\theta_i$, and
\begin{equation}
\widehat\theta_i-\theta_i
=
h_i+O_p\left(\frac{\rho}{\nu}\right).
\label{eq:nonzero_residual_remainder}
\end{equation}
For the complex Gaussian sketch,
\begin{equation}
\frac{\sqrt{\nu}\,(\widehat\theta_i-\theta_i)}{\rho}
\xrightarrow{d}\CN(0,1),
\label{eq:nonzero_residual_normal}
\end{equation}
whereas for the real Gaussian sketch,
\[
\frac{\sqrt{\nu}\,(\widehat\theta_i-\theta_i)}{\rho}
\xrightarrow{d}\RN(0,1).
\]

Let $\lambda_i(\rho)$ denote the eigenvalue of $A(\rho)$ that
converges to $\theta_i$ as $\rho\to0$. Then
\begin{equation}
\theta_i-\lambda_i(\rho)
=
\frac{\rho^2}{\psi_i}+O(\rho^4).
\label{eq:nonzero_residual_RR_error}
\end{equation}
If $\nu\rho^2\longrightarrow\gamma\in(0,\infty)$
then, for the complex Gaussian sketch,
\begin{equation}
\PP\left(
|\widehat\theta_i-\theta_i|
\le
|\theta_i-\lambda_i(\rho)|
\right)
\longrightarrow
1-\exp\left(-\frac{\gamma}{\psi_i^2}\right),
\label{eq:nonzero_residual_transition}
\end{equation}
whereas for the real Gaussian sketch,
\[
\PP\left(
|\widehat\theta_i-\theta_i|
\le
|\theta_i-\lambda_i(\rho)|
\right)
\longrightarrow
2\Phi\left(\frac{\sqrt{\gamma}}{\psi_i}\right)-1,
\]
where $\Phi$ is the standard normal distribution function.
In both cases, the probability tends to $0$ if
$\nu\rho^2\to0$ and to $1$ if $\nu\rho^2\to\infty$.
\end{proposition}
\begin{proof}
Let $d_j$ be the $j$th entry of $d$ in~\eqref{eq:arrowhead_sketch}. Then
$B_\Theta-B=d[\,\rho,c^*\,]$ and $(B_\Theta-B)e_1=\rho d$.
Taking $Q_\perp=e_{k+1}$, $a=e_j$, and $b=1$ in
\Cref{prop:gaussian_scalar} gives $\sqrt{\nu}\,d_j\sim t_\nu$ for
the real Gaussian sketch.
For the complex Gaussian sketch, $d$ has the distribution in
\eqref{eq:D_complex_student} with $b=1$. Taking the $j$th entry in
\eqref{eq:complex_student_representation} gives
\[
 \sqrt{\nu}\,d_j \overset{d}{=} \frac{\xi}{\sqrt{V/\nu}},
 \qquad \xi\sim\CN(0,1), \qquad V\sim\operatorname{Gamma}(\nu,1),
\]
where $\xi$ and $V$ are independent.
Since
$V/\nu\to1$ in probability, $\sqrt{\nu}\,d_j$ converges
in distribution to $\CN(0,1)$ in the complex case. In the real case,
$t_\nu$ converges in distribution to $\RN(0,1)$. As $k$ is fixed,
$\|d\|_2=O_p(\nu^{-1/2})$, and hence
\[
 \|B_\Theta-B\|_2
 =\|d\|_2\bigl(\rho^2+\|c\|_2^2\bigr)^{1/2}
 =O_p(\nu^{-1/2}).
\]

Choose a disk centred at $\theta_i$ whose closure is disjoint from
the spectrum $\spec(\widetilde B)$ of $\widetilde B$. Since $\theta_i$ is a simple eigenvalue of $B$
and $B_\Theta\to B$ in probability, with probability tending to one
$B_\Theta$ has exactly one eigenvalue $\widehat\theta_i$ in this disk,
counted with algebraic multiplicity. Let $\widehat y_i$ be the
corresponding left eigenvector, normalized so that $e_1^*\widehat y_i=1$.
Since $B=\diag(\theta_i,\widetilde B)$, the left eigenvector of $B$
for $\theta_i$, normalized by $e_1^*y_i=1$, is $y_i=e_1$.
Since the normalized eigenvector depends smoothly on the matrix near
$B$, $\|\widehat y_i-e_1\|_2=O_p(\nu^{-1/2})$.

By \eqref{eq:h_i}, $h_i=e_1^*(B_\Theta-B)e_1=\rho d_1$.
Using $\widehat y_i^*B_\Theta=\widehat\theta_i\widehat y_i^*$ and
$Be_1=\theta_i e_1$ gives
\[
 \widehat\theta_i-\theta_i
 =\widehat y_i^*(B_\Theta-B)e_1
 =\rho d_1+\rho(\widehat y_i-e_1)^*d
 =h_i+O_p(\rho/\nu).
\]
Consequently,
\[
 \frac{\sqrt{\nu}\,(\widehat\theta_i-\theta_i)}{\rho}
 =\sqrt{\nu}\,d_1+O_p(\nu^{-1/2}),
\]
which gives the stated limits for both sketches.

To obtain the Ritz-value error, write
\[
 \psi(\lambda)=\mu-\lambda+c^*(\lambda I-\widetilde B)^{-1}c,
\]
so that $\psi(\theta_i)=\psi_i$.
For $\lambda$ near $\theta_i$, the Schur complement of
$\lambda I-\widetilde B$ in $\lambda I-A(\rho)$, with $A(\rho)$ as in
\eqref{eq:arrowhead_family} and \eqref{eq:nonzero_residual_model}, is
\[
 \begin{bmatrix}
  \lambda-\theta_i & -\rho\\
  -\rho            & -\psi(\lambda)
 \end{bmatrix}.
\]
Equating its determinant to zero gives
$(\theta_i-\lambda)\psi(\lambda)=\rho^2$. Since $\psi_i>0$,
$\theta_i$ is a simple eigenvalue of $A(0)$. Hence $A(\rho)$ has
a unique eigenvalue $\lambda_i(\rho)$ converging to $\theta_i$, and
\[
 \theta_i-\lambda_i(\rho)
 =\frac{\rho^2}{\psi(\lambda_i(\rho))}=O(\rho^2).
\]
Analyticity of $\psi$ at $\theta_i$ now gives
$\psi(\lambda_i(\rho))=\psi_i+O(\rho^2)$, which proves
\eqref{eq:nonzero_residual_RR_error}.

Finally, by \eqref{eq:nonzero_residual_RR_error},
\[
 \frac{\sqrt{\nu}\,|\theta_i-\lambda_i(\rho)|}{\rho}
 =\sqrt{\nu\rho^2}\bigl(\psi_i^{-1}+O(\rho^2)\bigr).
\]
If $\nu\rho^2\to\gamma\in(0,\infty)$, the right-hand side tends to
$\sqrt{\gamma}/\psi_i$. Thus the probability that
$|\widehat\theta_i-\theta_i|\le|\theta_i-\lambda_i(\rho)|$ tends to
the probability that the modulus of the limiting normal variable is
at most $\sqrt{\gamma}/\psi_i$. This is $1-\exp(-\gamma/\psi_i^2)$
in the complex case and $2\Phi(\sqrt{\gamma}/\psi_i)-1$ in the real
case. If $\nu\rho^2\to0$, the threshold tends to zero and both
limiting distributions assign probability zero to the origin. If
$\nu\rho^2\to\infty$, the threshold tends to infinity and the
normalized Ritz-value perturbation is bounded in probability. The
corresponding probabilities tend to zero and one, respectively.
\end{proof}

The other residual norms $r_j$ and the separations
$\theta_i-\theta_j$, $j\ne i$, enter the limiting probability through $\psi_i$,
the denominator in the leading term of the Ritz-value error
\eqref{eq:nonzero_residual_RR_error}. When $c=0$, $\psi_i=\mu-\theta_i$,
and the real Gaussian limit agrees with \Cref{prop:sharp_model}.
\begin{proposition}\label[proposition]{thm:fixed_s_residual}
Consider the family \eqref{eq:nonzero_residual_model} with $k\ge2$
and $\rho\in\R$. Fix $s\ge k$ and use the same Gaussian sketch
$\Theta$ for every $\rho$, either the complex sketch
\eqref{eq:complex_gaussian_sketch} or, for real data, the real sketch
\eqref{eq:gaussian_sketch}. Write
\begin{equation}\label{eq:fixed_s_model}
 B_\Theta(\rho)=B+d[\,\rho,c^*\,],\qquad
 d=\begin{bmatrix}d_1\\ \widetilde d\end{bmatrix},
\end{equation}
where $d$ is defined in \eqref{eq:arrowhead_sketch}, and let
\begin{equation}\label{eq:K0}
 \omega_0=c^*(\theta_i I-\widetilde B)^{-1}\widetilde d.
\end{equation}
Almost surely, for all sufficiently small $|\rho|$, $B_\Theta(\rho)$
has a unique eigenvalue $\widehat\theta_i(\rho)$ near $\theta_i$, and
\begin{equation}\label{eq:fixed_s_expansion}
 \widehat\theta_i(\rho)-\theta_i
 =\frac{\rho d_1}{1-\omega_0}+O(\rho^2).
\end{equation}
The relative error in the first-order Ritz-value perturbation
$h_i=\rho d_1$ therefore satisfies
\begin{equation}\label{eq:fixed_s_relative_error}
 \frac{|\widehat\theta_i(\rho)-\theta_i-h_i|}
      {|\widehat\theta_i(\rho)-\theta_i|}
 \longrightarrow |\omega_0|,\qquad \rho\to0.
\end{equation}
\end{proposition}

\begin{proof}
By \Cref{prop:gaussian_scalar}, $d_1\ne0$ almost surely.
If $c=0$, then $\omega_0=0$. Otherwise,
$\omega_0=[\,0,c^*(\theta_i I-\widetilde B)^{-1}\,]d$ is a nonzero
linear functional of $d$, so the same proposition gives
$\PP(\omega_0=1)=0$.

For $\lambda$ near $\theta_i$, the rank-one determinant identity
$\det(I-uv^*)=1-v^*u$ gives
\[
 \frac{\det(\lambda I-B_\Theta(\rho))}
      {\det(\lambda I-\widetilde B)}
 =(\lambda-\theta_i)
   \bigl[1-c^*(\lambda I-\widetilde B)^{-1}\widetilde d\bigr]
   -\rho d_1,
\]
where the equality at $\lambda=\theta_i$ follows by continuity.
At $\rho=0$, the right-hand side has a simple zero at $\theta_i$,
since its derivative with respect to $\lambda$ is $1-\omega_0\ne0$.
The implicit function theorem gives a unique analytic eigenvalue
$\widehat\theta_i(\rho)$ near $\theta_i$, with
$\widehat\theta_i(0)=\theta_i$. Differentiating at $\rho=0$ gives
$(1-\omega_0)\widehat\theta_i'(0)=d_1$, which proves
\eqref{eq:fixed_s_expansion}. Since $d_1\ne0$,
$h_i/(\widehat\theta_i(\rho)-\theta_i)\to1-\omega_0$, giving
\eqref{eq:fixed_s_relative_error}.
\end{proof}

If $c\ne0$, then $\omega_0\ne0$ almost surely by
\Cref{prop:gaussian_scalar}, so the relative error in $h_i$ has a
nonzero limit as $r_i\to0$ with the sketch fixed.

\section{Application to randomized Arnoldi}
\label{sec:randomized_arnoldi}

We apply the results of Section~\ref{sec.gaussian} to randomized Arnoldi.
For a given $A\in\C^{n\times n}$ and nonzero $v\in\C^n$,
the Arnoldi process constructs a matrix
$Q_{m+1}=[Q_m,q_{m+1}]\in\C^{n\times(m+1)}$ with orthonormal columns
satisfying $q_1=v/\| v\|_2$ and
\begin{equation}
	AQ_m=Q_mB_m+\beta_m q_{m+1}e_m^*,
	\qquad B_m=Q_m^*AQ_m,
	\label{eq:standard_arnoldi_relation}
\end{equation}
where $\beta_m>0$ and $e_m$ is the last column of $I_m$.
Given a sketch matrix $\Theta\in\C^{s\times n}$ such that
$\Theta Q_{m+1}$ has full column rank, the randomized Arnoldi
process uses the inner product $(\Theta x)^*\Theta y$ on
$\range(Q_{m+1})$ for orthogonalization and normalization
to construct a matrix $V_{m+1}=[V_m,v_{m+1}]$ satisfying
$v_1=v/\|\Theta v\|_2$ and
\begin{equation}
	AV_m=V_mH_m+\eta_m v_{m+1}e_m^*,
	\qquad
        H_m=(\Theta V_m)^*\Theta AV_m
	\label{eq:randomized_arnoldi_relation}
\end{equation}
with $(\Theta V_{m+1})^*\Theta V_{m+1}=I_{m+1}$
and $\eta_m>0$~\cite{bagr25,gkss26}.
The first
$j$ columns of $Q_{m+1}$ and $V_{m+1}$ span the same Krylov subspace
$$
\mathcal K_j(A,v)=\Span\{v,Av,\ldots,A^{j-1}v\},
\qquad j=1,\ldots,m+1,
$$
provided neither process breaks down~\cite[Sec.~2.1]{gkss26}.
It follows that $V_m=Q_mR_m$ for some nonsingular upper triangular
matrix $R_m$. Let
\begin{equation}\label{def.BmTheta}
  B_{m,\Theta}=(\Theta Q_m)^\dagger\Theta AQ_m
\end{equation}
be the sketched projected matrix associated with $Q_m$.
Since $\Theta V_m$ has orthonormal columns,
\eqref{eq:randomized_arnoldi_relation} gives
\begin{equation}\label{eq:arnoldi_similarity}
  H_m=(\Theta V_m)^\dagger\Theta AV_m
     =R_m^{-1}B_{m,\Theta}R_m.
\end{equation}
By \eqref{eq:standard_arnoldi_relation}, the factorization
\eqref{eq:intro_factorization} applies with $Q_\perp=q_{m+1}$ and
$C=\beta_m e_m^*$. Hence
\begin{equation}\label{eq:arnoldi_rank_one}
  B_{m,\Theta}-B_m=\beta_m d_m e_m^*,
  \qquad d_m=(\Theta Q_m)^\dagger\Theta q_{m+1}.
\end{equation}
Thus only the last column can change under sketching, as observed
in~\cite[Sec.~6.7]{natr24}.
The eigenvalues of $H_m$ are therefore the sketched Ritz values
for $\mathcal K_m(A,v)$. To compare them with the
Ritz values, let $\theta_i$ be a simple eigenvalue of $B_m$, with
$x_i,y_i$ normalized as in \eqref{eq:eigenvector_normalization}.
The Ritz residual norm and first-order Ritz-value perturbation are
\begin{align}
	r_i&=\|AQ_mx_i-\theta_iQ_mx_i\|_2
	=\beta_m|e_m^*x_i|,
	\label{eq:arnoldi_ritz_residual}\\
	h_i&=y_i^*(B_{m,\Theta}-B_m)x_i
	=\beta_m(y_i^*d_m)(e_m^*x_i).
	\label{eq:arnoldi_first_order}
\end{align}
Suppose that $A$, $v$, and $m$ are fixed independently of the Gaussian
sketch $\Theta$, with $\dim\mathcal K_{m+1}(A,v)=m+1$ and $s\ge m+1$.
Then the Arnoldi basis $Q_{m+1}$ is independent of $\Theta$.
For $r_i>0$, \Cref{cor:ritz_gaussian} gives the distribution
of $h_i$ in \eqref{eq:arnoldi_first_order} with $k=m$, under the
respective assumptions for complex and real sketches.
By the similarity \eqref{eq:arnoldi_similarity}, the eigenvalue
expansion \eqref{eq:paired_expansion} of \Cref{thm:ritz_perturbation}
also applies to $H_m$.

Grigori et al.~\cite[Sec.~2.3, Eqs.~(2.6)--(2.8)]{gkss26}
recover the ordinary Ritz values by correcting the last column of $H_m$.
With $a_m=V_m^\dagger v_{m+1}$, multiplying
\eqref{eq:randomized_arnoldi_relation} on the left by $V_m^\dagger$
gives~\cite[Eq.~(3.3)]{ckn24}
\begin{equation}\label{eq:arnoldi_restoration}
  H_m+\eta_m a_m e_m^*
  =V_m^\dagger AV_m
  =R_m^{-1}B_mR_m,
\end{equation}
where the second equality follows from $V_m=Q_mR_m$.

At a prescribed Arnoldi step $m$, let $\theta_i$ be a simple Ritz value
with $r_i>0$, and let $\tau_i>0$ and $0<\alpha<1$. For a complex
Gaussian sketch of prescribed dimension $s\ge m+1$,
\Cref{cor:ritz_gaussian}\,(i) gives
\begin{equation}\label{eq:arnoldi_growth_criterion}
 \PP\{|h_i|\le\tau_i\}\ge 1-\alpha
 \quad\Longleftrightarrow\quad
 s-m+1\ge
 \frac{\log(1/\alpha)}
      {\log\!\left(1+\tau_i^2/(\kappa(\theta_i)^2r_i^2)\right)}.
\end{equation}
This probability bound holds separately at each prescribed step $m$.
A bound that holds simultaneously over several steps, or at a step
chosen using the same sketch, requires a separate argument.

\subsection{Ritz-value localization for Hermitian problems}
\label{sec:arnoldi_full_perturbation}

Let $A=A^*$ and suppose that $\dim\mathcal K_{m+1}(A,v)=m+1$.
Choose an orthonormal eigenbasis $X=[x_1,\ldots,x_m]$ of $B_m$,
with eigenvalues $\theta_1,\ldots,\theta_m$ and phases such that
$\beta_m e_m^*x_j=r_j\ge0$, where $r_j$ is given by
\eqref{eq:arnoldi_ritz_residual}.
For a sketch such that $\Theta Q_{m+1}$ has full column rank, set
$\widetilde d=X^*d_m$, with $d_m$ as in
\eqref{eq:arnoldi_rank_one}. Then
\eqref{eq:arnoldi_rank_one} and \eqref{eq:arnoldi_first_order} give
\begin{equation}
 X^*B_{m,\Theta}X
 =\diag(\theta_1,\ldots,\theta_m)
   +\widetilde d\begin{bmatrix}r_1&\cdots&r_m\end{bmatrix},
 \qquad h_i=r_i\widetilde d_i.
 \label{eq:arnoldi_diagonal_perturbation}
\end{equation}
Fix a simple Ritz value $\theta_i$ and define
\begin{equation}\label{eq:arnoldi_secular_definitions}
 \gamma_{ij}=\theta_i-\theta_j\quad(j\ne i),\qquad
 g_i=\min_{j\ne i}|\gamma_{ij}|,\qquad
 \omega_i(z)=\sum_{j\ne i}\frac{r_j\widetilde d_j}{\gamma_{ij}+z}.
 \end{equation}
For $m=1$, set $g_i=\infty$ and interpret sums over $j\ne i$ as zero.
Applying the rank-one determinant identity as in the proof of
\Cref{thm:fixed_s_residual}, now with $\lambda=\theta_i+z$ in
\eqref{eq:arnoldi_diagonal_perturbation}, gives, by continuity at $z=0$,
\begin{equation}
 \det((\theta_i+z)I-B_{m,\Theta})
 =\prod_{j\ne i}(\gamma_{ij}+z)
   \{z[1-\omega_i(z)]-h_i\},\qquad |z|<g_i.
 \label{eq:arnoldi_local_characteristic}
\end{equation}
Resolvent estimates and Rouch\'e's theorem have also been used to
localize eigenvalues for other random rank-one perturbations;
see, for example, \cite[Sec.~2]{duer23}.

For $0<\tau<g_i$, define
\begin{equation}
 q_i=\sup_{|z|\le\tau}|\omega_i(z)|,\qquad
 T_i(\widetilde d)
 =\tau\sum_{j\ne i}
 \frac{r_j|\widetilde d_j|}{|\gamma_{ij}|(|\gamma_{ij}|-\tau)}.
 \label{eq:arnoldi_variation_bound}
\end{equation}
\begin{lemma}
\label{lem:arnoldi_deterministic_localization}
Let $\theta_i$ be a simple eigenvalue of $B_m$ and let $0<\tau<g_i$ with $g_i$
as in~\eqref{eq:arnoldi_secular_definitions}.
Suppose that one of the conditions
\begin{align}
 |h_i|/\tau+q_i &< 1,
 \label{eq:arnoldi_localization_event}\\
 |h_i|/\tau+T_i(\widetilde d) &< |1-\omega_i(0)|
 \label{eq:arnoldi_shifted_localization_event}
\end{align}
holds. Then $B_{m,\Theta}$ has exactly one eigenvalue
$\widehat\theta_i$ in the disk $|\lambda-\theta_i|<\tau$.
This eigenvalue is simple, and $\delta_i=\widehat\theta_i-\theta_i$
satisfies $\delta_i[1-\omega_i(\delta_i)]=h_i$.
Under \eqref{eq:arnoldi_localization_event}, we have
\begin{equation}
 |\delta_i|\le\frac{|h_i|}{1-q_i},\qquad
 |\delta_i-h_i|\le\frac{|h_i|q_i}{1-q_i},
 \label{eq:arnoldi_full_remainder}
\end{equation}
and $\widehat\theta_i$ is the continuation of $\theta_i$ along
$B_m+u(B_{m,\Theta}-B_m)$, $0\le u\le1$.
\end{lemma}
\begin{proof}
Set $f_i(z)=z[1-\omega_i(z)]-h_i$. Since $\tau<g_i$, the product
in \eqref{eq:arnoldi_local_characteristic} does not vanish on
$|z|\le\tau$. Hence, for $|z|\le\tau$, $\theta_i+z$ is an eigenvalue
of $B_{m,\Theta}$ if and only if $f_i(z)=0$, with the same
multiplicity. In particular, any such $z$ satisfies
$z[1-\omega_i(z)]=h_i$.

Under \eqref{eq:arnoldi_localization_event}, on $|z|=\tau$,
\[
 |f_i(z)-z|\le\tau q_i+|h_i|<\tau.
\]
Rouch\'e's theorem therefore gives exactly one zero of $f_i$ in the
disk, counted with multiplicity.
At the zero $\delta_i$, we have
$|1-\omega_i(\delta_i)|\ge 1-q_i>0$ and
$\delta_i-h_i=\delta_i\omega_i(\delta_i)$, which give
\eqref{eq:arnoldi_full_remainder}.
Replacing $d_m$ by $u d_m$ multiplies both $h_i$ and $\omega_i$
by $u$. Condition \eqref{eq:arnoldi_localization_event} thus holds
for every $0\le u\le1$, giving a unique simple eigenvalue in the
disk throughout this interval, starting from $\theta_i$ at $u=0$.

For the second condition, the identity
\[
 \omega_i(z)-\omega_i(0)
 =-z\sum_{j\ne i}\frac{r_j\widetilde d_j}
                              {\gamma_{ij}(\gamma_{ij}+z)}
\]
implies $|\omega_i(z)-\omega_i(0)|\le T_i(\widetilde d)$ on the
closed disk. Condition \eqref{eq:arnoldi_shifted_localization_event}
ensures that $1-\omega_i(0)\ne0$ and, on $|z|=\tau$,
\[
 |f_i(z)-(1-\omega_i(0))z|
 \le\tau T_i(\widetilde d)+|h_i|
 <\tau|1-\omega_i(0)|.
\]
A second application of Rouch\'e's theorem proves the assertion.
\end{proof}

In the coordinates of \eqref{eq:fixed_s_model}, $\omega_i(0)$ is the
scalar defined in \eqref{eq:K0}. The second condition retains this
scalar, whereas the first bounds $\omega_i$ in modulus on the disk.

To bound the probability of the first condition, choose
$\tau<\rho<g_i$ and $0<t<1$. Define the real symmetric matrix
$M_i(\rho)\in\R^{m\times m}$ by zero entries in row and column $i$ and
\begin{equation}
 [M_i(\rho)]_{jk}=\frac{r_jr_k}{\gamma_{ij}\gamma_{ik}-\rho^2},
 \qquad j,k\ne i,
 \label{eq:arnoldi_complement_gram}
\end{equation}
and set
\begin{equation}
 L=(1-\tau^2/\rho^2)^{-1/2},\qquad
 W_i=\frac{r_i^2}{t\tau^2}e_ie_i^*
       +\frac{L^2}{1-t}M_i(\rho).
 \label{eq:arnoldi_joint_matrix}
\end{equation}
Both matrices are positive semidefinite, as shown in the proof below.
For a Hermitian positive semidefinite matrix $W$, with positive
eigenvalues $\mu_1,\ldots,\mu_q$ counted with multiplicity, define
\begin{equation}
 \prod_{j=1}^q[1+\mu_j(1-z)]^{-1}
 =\sum_{k=0}^{\infty}b_k z^k\quad(|z|<1),\qquad
 p_\nu(W)=\sum_{k=0}^{\nu-1}b_k,
 \label{eq:arnoldi_certificate_coefficients}
\end{equation}
where $\nu$ is a positive integer; set $p_\nu(0)=1$.

\begin{theorem}
\label{thm:arnoldi_joint_localization}
Let $A=A^*$, $v$ and $m$ be fixed independently of the complex
Gaussian sketch \eqref{eq:complex_gaussian_sketch}, with
$\dim\mathcal K_{m+1}(A,v)=m+1$ and $s\ge m+1$.
Let $\theta_i$ be a simple eigenvalue of $B_m$, with $r_i>0$, and
choose deterministic $0<\tau<\rho<g_i$ and $0<t<1$.
Form $W_i$ by \eqref{eq:arnoldi_complement_gram}--\eqref{eq:arnoldi_joint_matrix},
set $\nu=s-m+1$, and define
\begin{align}
 a&=\frac{r_i}{\tau},\qquad
 \sigma^2=\sum_{j\ne i}\frac{r_j^2}{|\gamma_{ij}|^2},\qquad
 c_i(\tau)=\sqrt{\frac{\pi}{2\mathrm e}}\,
 \frac{\tau^2}{r_i}\sum_{j\ne i}
       \frac{r_j}{|\gamma_{ij}|(|\gamma_{ij}|-\tau)},
 \label{eq:arnoldi_explicit_bound_parameters}\\
 P_0&=1-\frac{a^2}{a^2+\sigma^2}
          \left(1+\frac{1}{a^2+\sigma^2}\right)^{-\nu},\qquad
 \ell_{\nu,i}(\tau)=[P_0-c_i(\tau)]_+,
 \label{eq:arnoldi_explicit_probability}
\end{align}
where $[x]_+=\max\{x,0\}$ and $\mathrm e$ is the base of the
natural logarithm. Then
\begin{equation}
 \PP\{B_{m,\Theta}\text{ has exactly one eigenvalue in }
                  |\lambda-\theta_i|<\tau\}
 \ge\max\{p_\nu(W_i),\ell_{\nu,i}(\tau)\}.
 \label{eq:arnoldi_joint_probability}
\end{equation}
Eigenvalues are counted with algebraic multiplicity.
On the sufficient event $\widetilde d^*W_i\widetilde d<1$,
the localized eigenvalue also satisfies
\eqref{eq:arnoldi_full_remainder} and the continuation conclusion of
\Cref{lem:arnoldi_deterministic_localization}.
\end{theorem}

\begin{proof}
For $|z|<g_i$, expand
\[
 \omega_i(z)=\sum_{\ell=0}^{\infty}u_\ell\widetilde d\,z^\ell,
 \qquad (u_\ell)_i=0,\qquad
 (u_\ell)_j=\frac{(-1)^\ell r_j}{\gamma_{ij}^{\ell+1}}\quad(j\ne i),
\]
where $u_\ell\in\R^{1\times m}$. The geometric series gives
\[
 M_i(\rho)=\sum_{\ell=0}^{\infty}\rho^{2\ell}u_\ell^*u_\ell\succeq0.
\]
By Cauchy--Schwarz and \eqref{eq:arnoldi_joint_matrix},
\[
 q_i\le L\sqrt{\widetilde d^*M_i(\rho)\widetilde d},\qquad
 |h_i|/\tau+q_i\le\sqrt{\widetilde d^*W_i\widetilde d}.
\]
The last inequality uses
$(u+v)^2\le u^2/t+v^2/(1-t)$ for nonnegative scalars $u,v$.
Thus $\widetilde d^*W_i\widetilde d<1$ implies
\eqref{eq:arnoldi_localization_event}.

By \eqref{eq:D_complex_student}, with $Q=Q_m$, $Q_\perp=q_{m+1}$
and $b=1$, and \eqref{eq:complex_student_representation}, unitary
invariance gives
\begin{equation}
 \widetilde d\overset{d}{=}\frac{w}{\sqrt V},\qquad
 w\sim\mathcal N_{\C,m}(0,I_m),\qquad
 V\sim\operatorname{Gamma}(\nu,1),\qquad
 w\text{ and }V\text{ independent}.
 \label{eq:arnoldi_joint_gaussian_representation}
\end{equation}
\Cref{lem:localization_quadratic_probability} gives
$\PP\{\widetilde d^*W_i\widetilde d<1\}=p_\nu(W_i)$.
For the second condition in
\Cref{lem:arnoldi_deterministic_localization}, apply
\Cref{lem:localization_shifted_probability} with
\[
 \alpha_j=\frac{r_j}{\gamma_{ij}},\qquad
 \beta_j=\frac{\tau r_j}{|\gamma_{ij}|(|\gamma_{ij}|-\tau)},\qquad j\ne i.
\]
After division by $\sqrt V$, its event is
\eqref{eq:arnoldi_shifted_localization_event}, and its lower bound
is $\ell_{\nu,i}(\tau)$. Both sufficient events imply localization,
so either lower bound, and hence their maximum, applies.
\end{proof}

The proof uses only \eqref{eq:arnoldi_diagonal_perturbation} and
\eqref{eq:arnoldi_joint_gaussian_representation}. It therefore also
applies to the rank-one model \eqref{eq:nonzero_residual_model},
after a diagonal unitary change of coordinates makes its residual
coefficients nonnegative. No Arnoldi construction is required for
that model.

\begin{corollary}
\label{cor:arnoldi_inverse_square_localization}
Consider the family of Hermitian matrices of \Cref{thm:nonzero_residual_scaling}
with a complex Gaussian sketch, $k=m$, and $m,\widetilde B,c$
fixed.
Set $r_i=\rho$ and suppose that
$\nu\rho^2\to\gamma\in(0,\infty)$ as $\rho\downarrow0$,
where $\nu=s-m+1$.
For fixed $\chi>0$, set $\tau=\chi\rho^2$. Then
\[
 \ell_{\nu,i}(\tau)\longrightarrow 1-\exp(-\chi^2\gamma).
\]
Fix $0<\tau_0<g_i$ and form $W_i$ from
\eqref{eq:arnoldi_complement_gram}--\eqref{eq:arnoldi_joint_matrix}
using $\tau_0$ as the auxiliary radius.
If $t=t(\rho)$ satisfies
\[
 0<t<1,\qquad t\to1,\qquad \frac{\rho^2}{1-t}\to0,
\]
then
\begin{equation}
 p_\nu(W_i)\longrightarrow1-\exp(-\chi^2\gamma).
 \label{eq:arnoldi_inverse_square_probability}
\end{equation}
In particular, if $0<\alpha<1$ and
$\gamma>\log(1/\alpha)/\chi^2$, then, for all sufficiently small
$\rho$, $B_\Theta(\rho)$ has exactly one eigenvalue in
$|\lambda-\theta_i|<\chi\rho^2$ with probability at least $1-\alpha$.
\end{corollary}
\begin{proof}
Since $r_i=\rho$ and $\tau=\chi\rho^2$,
\eqref{eq:arnoldi_explicit_bound_parameters} gives
$a=1/(\chi\rho)$ and $c_i(\tau)=O(\rho^3)$, while $\sigma^2$
is fixed. Hence
\[
 \frac{a^2}{a^2+\sigma^2}\to1,\qquad
 \nu\log\!\left(1+\frac{1}{a^2+\sigma^2}\right)
 \to\chi^2\gamma.
\]
Substitution in \eqref{eq:arnoldi_explicit_probability} gives
the stated limit for $\ell_{\nu,i}(\tau)$.

By \Cref{lem:localization_quadratic_probability} and
\eqref{eq:arnoldi_joint_matrix},
\[
 p_\nu(W_i)=\PP\!\left\{\frac{w^*W_iw}{V}<1\right\},\qquad
 \frac{w^*W_iw}{V}
 =\frac{|w_i|^2}{t\chi^2\rho^2V}
  +\frac{L^2w^*M_i(\tau_0)w}{(1-t)V}.
\]
Here $M_i(\tau_0)$ is fixed, since its row and column $i$ are zero
and the complementary projected data are fixed.
Since $V/\nu\to1$ in probability, $L\to1$ and
$\nu(1-t)\to\infty$, the first term converges in distribution to
$|w_i|^2/(\chi^2\gamma)$ and the second tends to zero in probability.
The variable $|w_i|^2$ has the unit exponential distribution,
which proves \eqref{eq:arnoldi_inverse_square_probability}.
Under the strict inequality for $\gamma$, this limit exceeds
$1-\alpha$, and \Cref{thm:arnoldi_joint_localization} gives the
conclusion.
\end{proof}
By \Cref{thm:nonzero_residual_scaling}, with probability tending to
one, $\widehat\theta_i$ is the unique eigenvalue near $\theta_i$.
Since $\sqrt{\nu}\,\tau/\rho\to\chi\sqrt{\gamma}$,
\eqref{eq:nonzero_residual_normal} gives
\[
 \PP\{|\widehat\theta_i-\theta_i|<\tau\}
 \longrightarrow 1-\exp(-\chi^2\gamma).
\]
Thus both lower bounds attain the limiting probability of exactly
one eigenvalue in $|\lambda-\theta_i|<\tau$.

\section{Numerical experiments}
We examine when sketched projection degrades the eigenvalue accuracy available
from a given subspace, and how effectively the analysis predicts or controls
this degradation.

For a target eigenvalue $\lambda_i(A)$, let $\theta_i\in\Lambda(B_m)$ and
$\widehat\theta_i\in\Lambda(B_{m,\Theta})$ be selected as specified in each
experiment.
Define the eigenvalue errors
$$
\varepsilon_i=|\theta_i-\lambda_i(A)|,
\qquad
\widehat\varepsilon_i=|\widehat\theta_i-\lambda_i(A)|,
$$
and the Ritz-value perturbation
$$
p_i=|\widehat\theta_i-\theta_i|.
$$
The condition $p_i\le\varepsilon_i$ implies
$\widehat\varepsilon_i\le2\varepsilon_i$,
so that sketched projection preserves the eigenvalue accuracy of ordinary Rayleigh–Ritz to within a factor of two. We use this criterion to assess whether sketching materially degrades the accuracy available from a given subspace.

\subsection{Eigenvalue accuracy under sketched projection}\label{sec:projection_accuracy}

We consider three real symmetric matrices of size $n=128$,
\[
\begin{aligned}
 A_1&=\diag(0.1,d_2,\ldots,d_{128}),
 &d_j&=0.4+0.6(j-2)/126,\\
 A_2&=\diag(0.1,0.1001,f_3,\ldots,f_{128}),
 &f_j&=0.4+0.6(j-3)/125,\\
 A_3&=\tfrac14\operatorname{tridiag}(-1,2,-1),
\end{aligned}
\]
and order their eigenvalues $\lambda_j$ from smallest to largest.
We target $\lambda_1$.
For $A_1$, $\lambda_1$ is well separated from the remaining eigenvalues.
For $A_2$, $\lambda_1$ is close to $\lambda_2$,
while the pair $\{\lambda_1,\lambda_2\}$ is well separated from
the remaining eigenvalues.
For the scaled finite-difference Laplacian $A_3$,
the eigenvalues are $\sin^2(j\pi/258)$,
$j=1,\ldots,128$ so that several eigenvalues lie near $\lambda_1 =
\sin^2(\pi/258)$.

For each matrix, we compute an orthonormal basis $Q_k\in\R^{n\times k}$ by the Lanczos algorithm with full
reorthogonalization. The starting vector is proportional to the vector of all
ones for $A_1$ and $A_2$, and has components $v_j=1+j/128$ for $A_3$.
At each $k$, we take
\[
\theta_1=\lambda_{\min}(B_k),
\qquad
\widehat\theta_1\in
\underset{z\in\Lambda(B_{k,\Theta})}{\arg\min}|z-\theta_1|.
\]
We compare the Ritz-value error
$\varepsilon_1$ with quantiles of the sketched Ritz-value error
$\widehat\varepsilon_1$ over independent real Gaussian sketches
$\Theta\in\R^{s\times n}$ as in \eqref{eq:gaussian_sketch}, and
two sketch dimensions $s$.
Each comparison uses the same computed subspace for
Rayleigh--Ritz and sketched projection.

\begin{figure}[!htbp]
 \centering
 \includegraphics[width=.8\linewidth,height=.72\textheight,keepaspectratio]{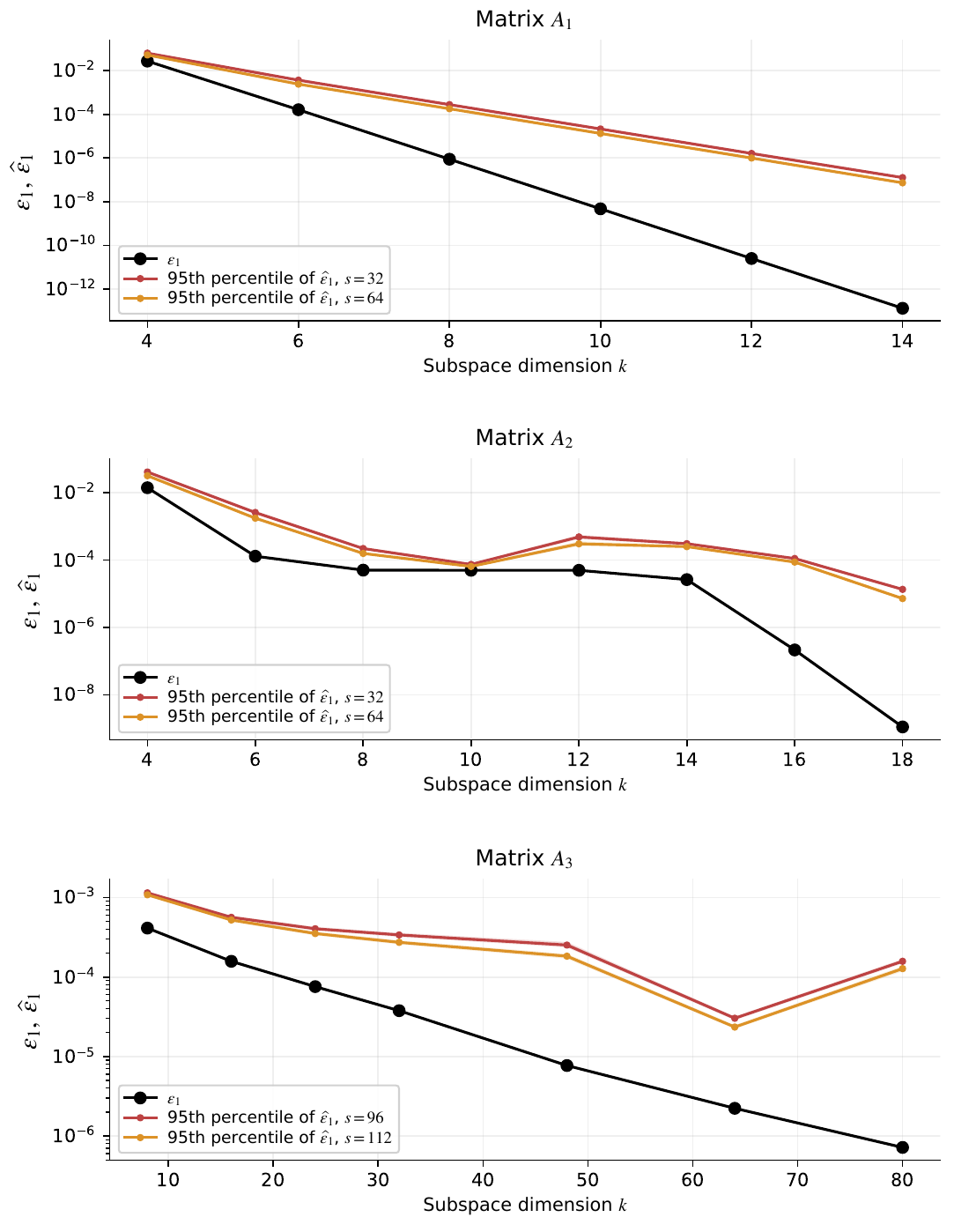}
\caption{Eigenvalue accuracy under sketched projection for $A_1$,
$A_2$, and $A_3$. The black curves show the ordinary Ritz-value error
$\varepsilon_1$. The red and orange curves show the empirical 95th
percentile of $\widehat\varepsilon_1$ over 10,000 independent real
Gaussian sketches at each subspace size and sketch dimension.
For each sketch, $\widehat\theta_1$ is the sketched Ritz value nearest
to $\theta_1$.}
 \label{fig:lanczos_accuracy}
\end{figure}

The plots in Figure~\ref{fig:lanczos_accuracy} show that the Ritz-value errors
$\varepsilon_1$ decrease much faster than the sketched Ritz-value errors,
although perhaps not immediately as is the case for the matrix $A_2$.
So the difference in accuracy grows with $k$.

To relate the plotted errors to the first-order Ritz-value perturbation
$h_1$, we write
\[
  \widehat\theta_1-\lambda_{\min}(A)
  =(\widehat\theta_1-\theta_1)+(\theta_1-\lambda_{\min}(A)).
\]
When $\varepsilon_1\ll|\widehat\theta_1-\theta_1|$ and $h_1$
approximates $\widehat\theta_1-\theta_1$ to small relative error,
we have $\widehat\varepsilon_1\approx |h_1|$.

The plots show that increasing $s$ only yields a modest improvement in the
plotted percentiles of $\widehat\varepsilon_1$. Since $B_k$ is symmetric,
$\kappa(\theta_1)=1$ and by Corollary~\ref{cor:ritz_gaussian}(ii), the 95th
percentile of $|h_1|$ is $r_1 t_{s-k+1,0.975}/\sqrt{s-k+1}$.
For fixed $k$ and large $s$, this percentile decreases approximately
as $(s-k+1)^{-1/2}$. For $A_1$ at $k=12$, increasing $s$ from 32
to 64 multiplies the percentile by
\[
  \frac{t_{53,0.975}}{t_{21,0.975}}\sqrt{\frac{21}{53}}
  \approx 0.61.
\]
For comparison, the empirical 95th percentile of the sketched
Ritz-value error $\widehat\varepsilon_1$ at $s=64$ is about
$0.62$ times that at $s=32$.

For $A_2$ from $k=10$ to $k=12$, and for $A_3$ from $k=64$ to $k=80$,
the Ritz residual norm $r_1$ increases.
In both cases $\theta_1$ moves closer to $\lambda_1$, while the
component of the first Ritz residual in the invariant subspace
associated with $\lambda_3,\ldots,\lambda_{128}$ grows in norm.
For $A_2$, this occurs as the Lanczos subspace begins to resolve
the close pair: the second Ritz value drops from $0.4051$ to $0.1152$
and its Ritz vector lies increasingly in $\operatorname{span}\{e_1,e_2\}$.
At fixed $s$, the increase in $r_1$ and the decrease in $s-k+1$
both raise the 95th percentile of $|h_1|$
by Corollary~\ref{cor:ritz_gaussian}(ii), consistent with the rise
in the plotted percentile of $\widehat\varepsilon_1$.

\subsection{Accuracy of the first-order approximation}
\label{sec:controlled_first_order}

At fixed sketch dimension $s$,
we want to understand if reducing the target Ritz residual
norm $r_1$ improves the relative accuracy of $h_1$ as an approximation
to $\widehat\theta_1-\theta_1$. We vary $r_1$, the other Ritz residual
norms, and the separation of $\theta_1$ from the other Ritz values in turn.

We use the real symmetric arrowhead matrix $A(\rho)$ in
\eqref{eq:arrowhead_family} with $n=256$, $k=6$, $i=1$, and
$0<\gamma<0.2$. We take
\begin{equation}\label{eq:controlled_family}
\begin{aligned}
 (\Delta_{11},\ldots,\Delta_{66})&=(0,\gamma,0.2,0.4,0.6,0.8),&
 (a_1,\ldots,a_6)&=(\rho,\beta,\beta,\beta,\beta,\beta),\\
 \Delta_{jj}&=1+j/n,&
 a_j&=1/\sqrt{n-7},\qquad 7\le j<n.
\end{aligned}
\end{equation}
For each pair $(\beta,\gamma)$, we fix the last diagonal entry at
$\mu=1+\sum_{j=2}^{n-1}a_j^2/\Delta_{jj}$.
With $Q=[e_1,\ldots,e_6]$, the Ritz values are
$\theta_j=\Delta_{jj}$ for $1\le j\le6$. The target Ritz value
$\theta_1=0$ is separated from $\theta_2$ by $\gamma$, and the
Ritz residual norms are $r_1=|\rho|$ and $r_2=\cdots=r_6=|\beta|$.

For each $s\in\{32,128\}$, we draw 20,000 independent real Gaussian
sketches as in \eqref{eq:gaussian_sketch} and use the same sketches
for all choices of $(\rho,\beta,\gamma)$. For each sketch we compute
$d=(\Theta Q)^\dagger\Theta e_n$ by Householder QR factorization.
By \eqref{eq:arrowhead_sketch},
\[
 B_\Theta=B+d[\,\rho,\beta,\beta,\beta,\beta,\beta\,],
 \qquad h_1=\rho d_1.
\]
Thus, at a given $\rho$, changing $\beta$ or $\gamma$ leaves $h_1$
unchanged for each sketch. We take $\widehat\theta_1$ to be an
eigenvalue of $B_\Theta$ nearest to zero.

Since $\theta_1=0$, the relative error in $h_1$ is
$|\widehat\theta_1-h_1|/|\widehat\theta_1|$. The sketched projected
matrix above has the form \eqref{eq:fixed_s_model}, so
\eqref{eq:fixed_s_relative_error} gives, almost surely,
\begin{equation}\label{eq:controlled_relative_error}
 \frac{|\widehat\theta_1-h_1|}{|\widehat\theta_1|}
 \longrightarrow
 \left|\beta\sum_{j=2}^6\frac{d_j}{\theta_j}\right|
 \qquad\text{as $\rho\to0$.}
\end{equation}
By Proposition~\ref{prop:gaussian_scalar}(ii), the 95th percentile
of this limit is
\begin{equation}\label{eq:limit}
 \frac{t_{\nu,0.975}}{\sqrt{\nu}}\,
 |\beta|\left(\sum_{j=2}^6\theta_j^{-2}\right)^{1/2},
 \qquad \nu= s-5.
\end{equation}

\begin{table}[!htbp]
\centering
\caption{Empirical 95th percentile of the relative error
$|\widehat\theta_1-h_1|/|\widehat\theta_1|$ over 20,000 real
Gaussian sketches.}
\label{tab:controlled_first_order}
\begin{tabular}{rrrrr}
\toprule
&&& \multicolumn{2}{c}{$|\widehat\theta_1-h_1|/|\widehat\theta_1|$}\\
\cmidrule(lr){4-5}
$\rho$ & $\beta$ & $\gamma$ & $s=32$ & $s=128$\\
\midrule
$10^{-3}$ & $0.2$   & $0.05$  & $1.65$   & $0.741$\\
$10^{-6}$ & $0.2$   & $0.05$  & $1.65$   & $0.74$\\
$10^{-3}$ & $0.005$ & $0.05$  & $0.0413$ & $0.0185$\\
$10^{-3}$ & $0.2$   & $0.002$ & $39.6$   & $17.6$\\
\bottomrule
\end{tabular}
\end{table}

In the first two rows of Table~\ref{tab:controlled_first_order},
reducing the residual $r_1=\rho$ by three orders of magnitude has little
effect on the 95th percentile of the relative error in $h_1$. At both values of
$\rho$, the empirical percentiles are close to the limiting values $1.65$ for
$s=32$ and $0.745$ for $s=128$ provided by~\eqref{eq:limit}.
The other Ritz residual norms $r_j=|\beta|$, $j=2,\ldots,6$, and the
Ritz-value gap $\gamma$ have a much greater effect on this percentile.
At
$\rho=10^{-3}$ and $s=32$, reducing the other five residual norms from $0.2$ to
$0.005$ lowers the percentile by a factor of about $40$.
Keeping the residual norms $\beta$ at $0.2$ and narrowing the gap $\gamma$
from $0.05$ to $0.002$ raises it by a factor of about $24$.

Even when $h_1$ approximates the Ritz-value perturbation accurately,
the perturbation itself can be large compared with the Ritz-value
error.
Here the errors $\varepsilon_1$ and $\widehat\varepsilon_1$ are
measured relative to $\lambda_1(A(\rho))=\lambda_{\min}(A(\rho))$.
In the third row with $s=32$, the 95th percentile of the
relative error in $h_1$ is $4.13\%$, yet the 95th percentile of
$\widehat\varepsilon_1/\varepsilon_1$ is $397$.

\FloatBarrier

\subsection{Sketch dimension and quadratic Ritz-value accuracy}
\label{sec:numerical_actual_dimension}

We first examine the inverse-square dependence in
\Cref{thm:nonzero_residual_scaling}, with the projected matrix
and the other Ritz residuals fixed. In \eqref{eq:arrowhead_family},
take $n=7$, $k=6$, $i=1$, and
\[
 \Delta=\diag(0,0.05,0.2,0.4,0.6,0.8),\qquad
 a(\rho)=(\rho,0.2,0.2,0.2,0.2,0.2)^T,\qquad \mu=\frac{133}{60}.
\]
The target Ritz value is $\theta_1=0$, with residual norm $r_1=\rho$,
and $\psi_1=1$. Its ordinary Ritz-value error satisfies
$\varepsilon_1(\rho)=-\lambda_{\min}(A(\rho))
=\rho^2+O(\rho^4)$. We use the computed eigenvalue of $A(\rho)$
to set the tolerance, rather than its asymptotic expression.

\begin{figure}[!htbp]\centering
 \includegraphics[width=\linewidth]{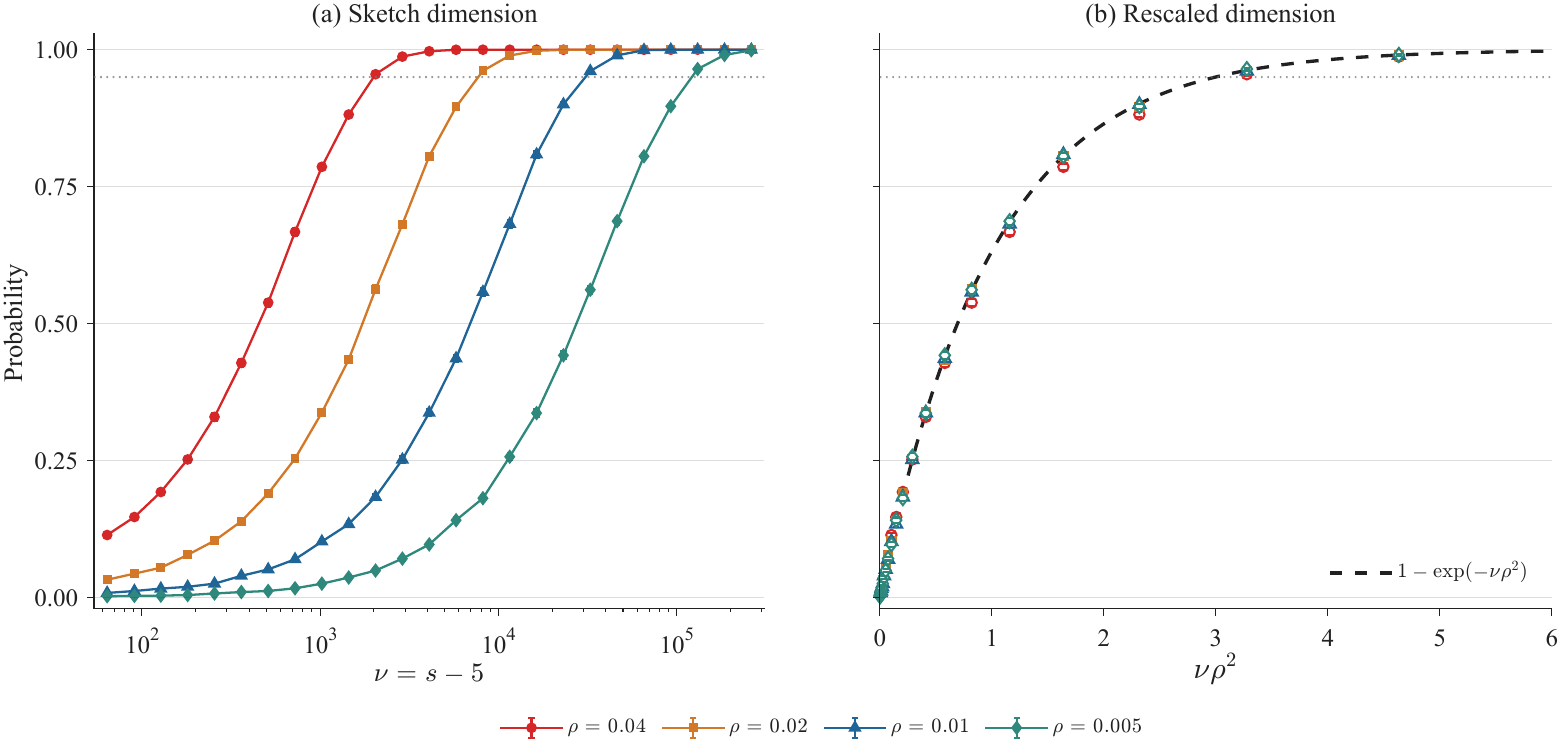}
 \caption{Probability that the full Ritz-value perturbation does not
 exceed the ordinary Ritz-value error for $A(\rho)$ and the fixed
 subspace $\operatorname{range}(Q)$.
 Left: empirical probabilities against $\nu=s-5$, on a logarithmic
 horizontal scale. Right: the same results against $\nu\rho^2$,
 restricted to $0\le\nu\rho^2\le6$, together with the limiting curve
 $1-\exp(-\nu\rho^2)$. Each point uses 20,000 independent samples;
 error bars are pointwise $95\%$ Wilson binomial confidence intervals.
 The grey horizontal line marks probability $0.95$.}
 \label{fig:inverse_square}
\end{figure}

For each $\rho\in\{0.04,0.02,0.01,0.005\}$, we use the common grid
\[
 \nu_j=\operatorname{round}(2^{6+j/2}),\qquad
 j=0,\ldots,24,\qquad s=\nu_j+5.
\]
At each configuration, 20,000 independent complex Gaussian
couplings are generated as $d=w/\sqrt{V}$, where
$w\sim\CN(0,I_6)$ and $V\sim\operatorname{Gamma}(\nu_j,1)$ are
independent. We match $\widehat\theta_1$ by continuation from
$\theta_1$ along $B+t d\,a(\rho)^T$, $0\le t\le1$, and estimate
\[
 \PP\bigl(|\widehat\theta_1-\theta_1|\le\varepsilon_1(\rho)\bigr).
\]
Figure~\ref{fig:inverse_square} plots these probabilities against
$\nu$ and $\nu\rho^2$. As $\rho$ decreases, the transition to
probabilities near one shifts to larger sketch dimensions.
On the rescaled axis, the probabilities approach
$1-\exp(-\nu\rho^2)$, as predicted by
\Cref{thm:nonzero_residual_scaling} for $\psi_1=1$.
The discrepancy is still visible for $\rho=0.04$.
The limiting curve reaches $0.95$ at $\nu\rho^2=\log20$:
halving the residual therefore requires approximately four times
the effective sketch dimension $\nu$ to retain this probability.

\FloatBarrier

We next return to the matrices of size $256$ in
\eqref{eq:controlled_family}, with $\rho=10^{-3}$ and
\[
 (\beta,\gamma)=(0.005,0.05)\quad\hbox{or}\quad(0.2,0.002).
\]
We apply ordinary Lanczos with two passes of full reorthogonalization
and starting vector $q_1=n^{-1/2}\mathbf{1}_n$, where $\mathbf{1}_n$
is the vector of $n$ ones. We compute the Lanczos data and the
reference eigenvalue using 70 decimal digits, and apply
Gaussian-sketched Rayleigh--Ritz extraction at each selected step. Here
$\theta_1=\lambda_{\min}(B_m)$, its residual norm $r_1$, and its
error $\varepsilon_1$ all depend on $m$.

With $\tau_1=\varepsilon_1$ and $\alpha=0.05$,
\eqref{eq:arnoldi_growth_criterion} gives the smallest admissible
sketch dimension
\begin{equation}
 s_m=m-1+\max\left\{2,
 \left\lceil
 \frac{\log20}{\log\bigl(1+\varepsilon_1^2/r_1^2\bigr)}
 \right\rceil\right\}.
 \label{eq:numerical_actual_dimension}
\end{equation}
For a complex Gaussian sketch, this ensures
$\PP(|h_1|\le\varepsilon_1)\ge0.95$ for the first-order term.
We select $s_m$ separately at each $m$, before drawing the sketches.

For each pair $(m,s_m)$, we use 20,000 independent samples of the
coupling in \eqref{eq:arnoldi_joint_gaussian_representation}, with
the sketched eigenvalue matched by continuation. Writing
$\delta_1=\widehat\theta_1-\theta_1$, we report in
Table~\ref{tab:actual_dimension_selection} the empirical
probability $\widehat P_m$ of $|\delta_1|\le\varepsilon_1$ and
the empirical quantile
\[
 q_{0.95}^{R}
 =q_{0.95}\left(\frac{|\delta_1-h_1|}{|\delta_1|}\right).
\]
\begin{table}[tbp]
\centering\small
\caption{Sketch dimensions selected by
\eqref{eq:numerical_actual_dimension}, using the actual ordinary
Ritz residual and error. The last two columns are percentages,
computed from 20,000 independent samples at each $m$ and $s_m$.}
\label{tab:actual_dimension_selection}
\begin{tabular}{rrrrrr}
\toprule
$m$ & $r_1$ & $\varepsilon_1$ & $s_m$ & $\widehat P_m$ &
$q_{0.95}^{R}$\\
\midrule
\multicolumn{6}{c}{$\beta=0.005,\quad \gamma=0.05$}\\
\midrule
10 & $3.97703\times10^{-2}$ & $7.04303\times10^{-3}$ & $107$ & $94.275$ & $27.4$\\
11 & $4.11786\times10^{-2}$ & $4.25009\times10^{-3}$ & $293$ & $94.535$ & $18.8$\\
12 & $2.93417\times10^{-2}$ & $7.97141\times10^{-4}$ & $4\,072$ & $94.790$ & $3.69$\\
13 & $6.45261\times10^{-3}$ & $3.22799\times10^{-5}$ & $119\,718$ & $95.125$ & $0.183$\\
14 & $1.60833\times10^{-3}$ & $2.79079\times10^{-6}$ & $994\,965$ & $95.045$ & $0.0456$\\
\midrule
\multicolumn{6}{c}{$\beta=0.2,\quad \gamma=0.002$}\\
\midrule
10 & $1.35988\times10^{-2}$ & $2.75600\times10^{-4}$ & $7\,305$ & $95.090$ & $1.33$\\
11 & $5.48361\times10^{-3}$ & $7.55931\times10^{-5}$ & $15\,776$ & $94.990$ & $0.664$\\
14 & $1.27077\times10^{-4}$ & $4.41041\times10^{-5}$ & $40$ & $95.535$ & $7.65$\\
15 & $5.75189\times10^{-5}$ & $4.40910\times10^{-5}$ & $21$ & $95.305$ & $34.1$\\
16 & $1.31003\times10^{-4}$ & $4.40775\times10^{-5}$ & $43$ & $90.020$ & $83.8$\\
\bottomrule
\end{tabular}
\end{table}

For $(\beta,\gamma)=(0.005,0.05)$, the ordinary Ritz-value error
$\varepsilon_1$ is close to $r_1^2$ at $m=12,13,14$. This explains
why a smaller residual calls for a larger sketch. With
$\nu=s_m-m+1$, the 95th percentile of $|h_1|$ is
$r_1\sqrt{20^{1/\nu}-1}$, or approximately
$r_1\sqrt{\log(20)/\nu}$ for large $\nu$. Thus, when
$\varepsilon_1\approx r_1^2$, keeping this percentile below
$\varepsilon_1$ calls for $\nu$ to grow approximately as $r_1^{-2}$.
At all three steps the observed fraction of samples for which
$|\widehat\theta_1-\theta_1|\le\varepsilon_1$ is close to $95\%$,
but the selected sketch dimension already exceeds $n=256$.

For $(\beta,\gamma)=(0.2,0.002)$, the ordinary Ritz-value error
changes little over $m=14,15,16$. The decrease in $r_1$ from
$m=14$ to $m=15$ therefore allows a smaller sketch for the same
first-order probability criterion. At $m=16$, $r_1$ increases
again and the rule selects $s_m=43$. For this dimension,
$\PP\{|h_1|\le\varepsilon_1\}=0.9504$, whereas only $90.02\%$
of the sampled Ritz-value perturbations satisfy
$|\widehat\theta_1-\theta_1|\le\varepsilon_1$. Thus a dimension
chosen to give $95\%$ probability for $h_1$ can fall short of
that target for the Ritz-value perturbation itself.

\subsection{Arnoldi steps to reach a prescribed eigenvalue accuracy}
\label{sec:arnoldi_convergence}

We compare the numbers of Arnoldi steps required by ordinary and
sketched projection to approximate the smallest eigenvalue to within
$10^{-8}$. We use the diagonal matrices $A_1$ and $A_2$ from
Section~\ref{sec:projection_accuracy} and the nonsymmetric matrices
\[
  \widetilde A_j=T A_j T^{-1},\qquad j=1,2,
  \qquad T=I+0.3e_1e_3^T.
\]
All four matrices have smallest eigenvalue $\lambda_1=0.1$.
The next eigenvalue is $0.4$ for $A_1$ and $\widetilde A_1$,
and $0.1001$ for $A_2$ and $\widetilde A_2$.

For each matrix, we generate the Arnoldi basis from the normalized
vector of ones, with two passes of full reorthogonalization.
We take $m=4,\ldots,24$ for $A_1$ and $\widetilde A_1$, and
$m=4,\ldots,32$ for $A_2$ and $\widetilde A_2$. At each step,
$\theta_1$ is the ordinary Ritz value with smallest real part and
$\widehat\theta_1$ is the sketched Ritz value nearest to $\theta_1$.
For each matrix we use $20\,000$ independent complex Gaussian
sketches with $s=64$, keeping each sketch fixed as $m$ increases.
By Gaussian rotational invariance, we can generate the sketches
directly in the orthonormal Arnoldi coordinates. We use the same
Gaussian arrays for $A_j$ and $\widetilde A_j$.

\begin{figure}[!htbp]
 \centering
 \includegraphics[width=\linewidth]{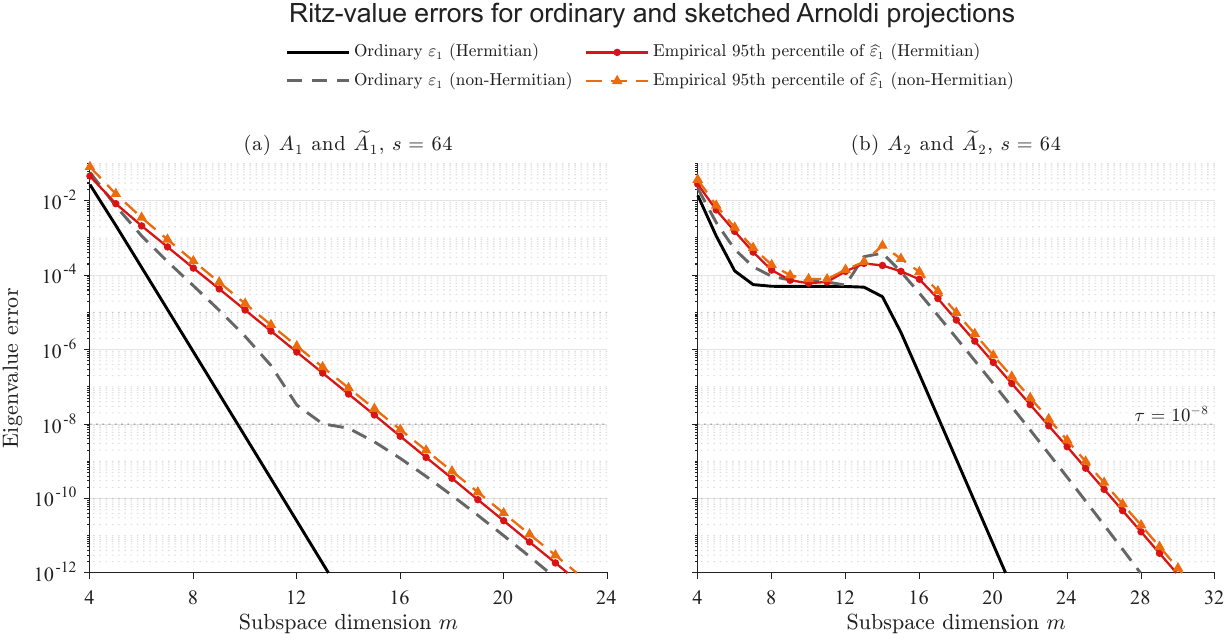}
 \caption{Ritz-value errors for $A_j$ and $\widetilde A_j$, $j=1,2$,
 with $s=64$. The black solid and grey dashed curves show
 $\varepsilon_1$ for $A_j$ and $\widetilde A_j$, respectively.
 The red solid and orange dashed curves show the corresponding
 empirical 95th percentiles of $\widehat\varepsilon_1$.
 The dotted line marks $10^{-8}$. Ordinary Ritz-value errors
 below $10^{-14}$ are omitted.}
 \label{fig:convergence_A123}
\end{figure}

Figure~\ref{fig:convergence_A123} shows the ordinary Ritz-value error
$\varepsilon_1$ and the empirical 95th percentile of the sketched
Ritz-value error $\widehat\varepsilon_1$ at each step. To obtain an
iteration count for each sketch, we record the first tested step at
which $\widehat\varepsilon_1\le 10^{-8}$. For $A_1$ and $A_2$,
ordinary projection reaches this accuracy at steps $10$ and $18$,
respectively, and the 95th percentiles of the sketched counts are
$16$ and $23$. For $\widetilde A_1$ and $\widetilde A_2$, the
corresponding counts are $14$ and $22$ for ordinary projection,
and $16$ and $24$ for sketched projection at the 95th percentile.
Thus passing from $A_j$ to $\widetilde A_j$ delays ordinary
projection by four steps in both cases, while the 95th percentile
of the sketched count increases by at most one step.

For $A_1$, the spectrum helps explain why sketched projection
requires more steps. Since all eigenvalues other than $\lambda_1$
lie in $[0.4,1]$, the Ritz-value error satisfies
\[
  \frac{r_1^2}{1-\theta_1}
  \le \varepsilon_1 \le
  \frac{r_1^2}{0.4-\theta_1},
  \qquad 0.1<\theta_1<0.4.
\]
Thus $\varepsilon_1$ decreases as $r_1^2$ near $\lambda_1$.
By \Cref{cor:ritz_gaussian}, the 95th percentile of the modulus
of the first-order Ritz-value perturbation is
\[
  b_{1,0.05}(s)
  =\kappa(\theta_1)r_1\sqrt{20^{1/(s-m+1)}-1}.
\]
For $A_1$, $\kappa(\theta_1)=1$, and the factor multiplying $r_1$
increases with $m$ at fixed $s$. For both $A_1$ and $\widetilde A_1$,
the empirical 95th percentile of the Ritz-value perturbation
$p_1=|\widehat\theta_1-\theta_1|$ differs from this prediction by
less than $1.4\%$ over $m=8,\ldots,20$. Since
$|\widehat\varepsilon_1-p_1|\le\varepsilon_1$, a perturbation
appreciably larger than $\varepsilon_1$ determines the accuracy of
the sketched Ritz value.

By \eqref{eq:arnoldi_restoration}, the correction of Grigori
et al.~\cite{gkss26} recovers the ordinary Ritz values on each
Krylov subspace in exact arithmetic. The ordinary iteration counts
above therefore apply also to the corrected projection.

\subsection{Lower bounds for the localization probability}

We compare the lower bounds $p_\nu(W_1)$ and
$\ell_{\nu,1}(\tau)$ in \Cref{thm:arnoldi_joint_localization}
for localization at the scale of the ordinary Ritz-value error.
We consider the real diagonal matrices
\[
 A(\xi)=\operatorname{diag}(0,\xi,f_3,\ldots,f_n),
 \qquad
 f_j=1+3\frac{j-3}{n-3},\quad j=3,\ldots,n,
\]
where $n=10000$ and $\xi\in\{0.005,0.01,0.02\}$.
Only the second diagonal entry varies; the remaining nonzero
entries are equally spaced in $[1,4]$ and remain fixed.

For each matrix, we perform $m=12$ Lanczos steps with two passes
of full reorthogonalization and starting vector
$q_1=n^{-1/2}\mathbf{1}_n$.
With target index $i=1$, we take
\[
\begin{gathered}
 \theta_1=\lambda_{\min}(B_m),\qquad
 \lambda_1(A(\xi))=\lambda_{\min}(A(\xi))=0,\\
 \tau=\varepsilon_1=|\theta_1-\lambda_1(A(\xi))|=\theta_1.
\end{gathered}
\]
All three cases satisfy $0<\tau<g_1$.
For each tested sketch dimension $s$, we use $20000$ independent
complex Gaussian sketches and record the proportion for which
$B_{m,\Theta}$ has exactly one eigenvalue in
$|\lambda-\theta_1|<\tau$, counted with algebraic multiplicity.
At each $s$, the same coupling samples in the ordinary Ritz
eigenvector coordinates are used for the three values of $\xi$.
For the bound $p_\nu(W_1)$, the auxiliary parameters
$\tau<\rho<g_1$ and $0<t<1$ are chosen independently of the
sketches to maximize
$p_\nu(W_1)$ over a prescribed finite grid, separately
for each matrix and each $s$.

\begin{figure}[!htbp]
 \centering
 \includegraphics[width=\linewidth]{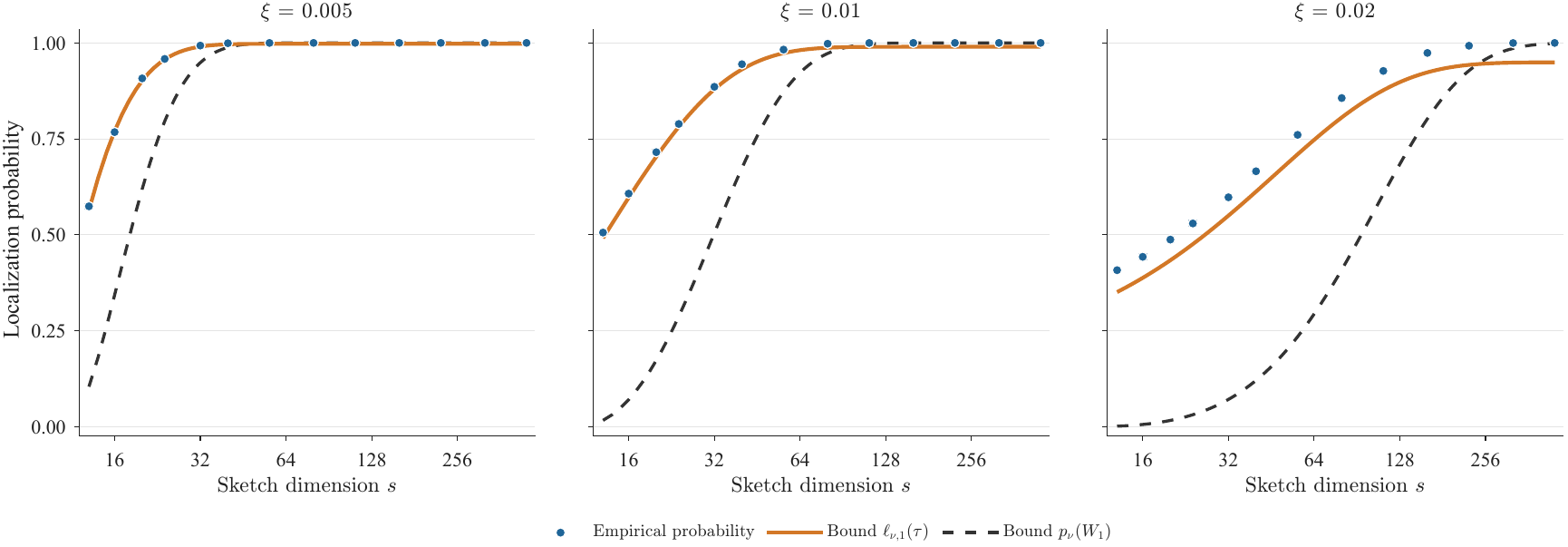}
 \caption{Lower bounds for the Ritz-value localization probability
 for $\xi=0.005$, $0.01$, and $0.02$, with target
 $\theta_1=\lambda_{\min}(B_m)$ and $\tau=\varepsilon_1$.
 The orange solid curve is $\ell_{\nu,1}(\tau)=[P_0-c_1(\tau)]_+$,
 and the black dashed curve is $p_\nu(W_1)$, where $\nu=s-m+1$.
 The blue points show the empirical probability that $B_{m,\Theta}$
 has exactly one eigenvalue in $|\lambda-\theta_1|<\tau$, counted
 with algebraic multiplicity, from 20,000 independent complex
 Gaussian sketches at each sketch dimension. The error bars are
 pointwise 95\% Wilson confidence intervals.}
 \label{fig:yz_gap_bound_comparison}
\end{figure}

Figure~\ref{fig:yz_gap_bound_comparison} shows that
$\ell_{\nu,1}(\tau)$ is substantially tighter than $p_\nu(W_1)$
for the smaller sketch dimensions in these tests.
For $\xi=0.02$ and $s=32$, the two bounds are approximately
$0.5499$ and $0.0710$, respectively, while the empirical
localization probability is $0.59765$.
The bound $\ell_{\nu,1}(\tau)$ is based on the second condition
in \Cref{lem:arnoldi_deterministic_localization}, which retains
$|1-\omega_1(0)|$.
This can reduce the conservatism introduced by bounding
$\omega_1$ in modulus over the disk.

The differences between the three panels depend on the
projected data, not only on the separation $\xi$ between the
two smallest eigenvalues of $A(\xi)$.
As $\xi$ increases from $0.005$ to $0.02$, the computed Ritz-value
separation $g_1$ decreases from approximately $0.759$ to $0.102$,
while $r_1/\tau$ increases from $1.67$ to $5.39$.
The other Ritz residuals also change.
Thus these comparisons do not isolate the effect of the
Ritz-value separations.

For larger $s$, $p_\nu(W_1)$ becomes tighter.
The bound $\ell_{\nu,1}(\tau)$ approaches $[1-c_1(\tau)]_+$
because its correction term is independent of $s$.
For $\xi=0.02$, $c_1(\tau)\approx0.05060$, so its limiting
value is approximately $0.94940$.
It therefore cannot certify a localization probability
of $0.95$ in this case, although the empirical probabilities
approach one as $s$ increases.
By contrast, $p_\nu(W_1)$ tends to one for fixed admissible
auxiliary parameters.
The crossing of the two curves shows why we take the maximum
of the two lower bounds in \Cref{thm:arnoldi_joint_localization}.

\section{Conclusion}
\label{sec:conclusion}

We have analysed the perturbation of ordinary Ritz values under
Gaussian-sketched Rayleigh--Ritz extraction from a fixed subspace.
The factorization $B_\Theta-B=D_\Theta C$ gives exact finite-sample
laws for the first-order perturbation of a simple Ritz value:
an $F$ law for its normalized squared modulus in the complex case,
and a Student law under the corresponding real assumptions.
These laws identify the dependence on the Ritz residual norm,
eigenvalue conditioning, and sketch dimension.

For Hermitian problems, retaining quadratic Ritz-value accuracy
can require $s-k+1$ to grow in proportion to $r_i^{-2}$.
The explicit families establish the sharpness of this dependence
and give the limiting probability that the full perturbation
does not exceed the ordinary Ritz-value error.
At fixed sketch dimension, reducing one Ritz residual need not
make the first-order approximation relatively more accurate,
because the other Ritz pairs can alter the leading term.

For Hermitian problems with a complex Gaussian sketch, the
rank-one perturbation in randomized Arnoldi permits finite-sample
bounds for Ritz-value localization.
The experiments show how the resulting accuracy loss depends on
the target residual, the other Ritz pairs, and the sketch dimension.
The same rank-one perturbation is removed by similarity
restoration~\cite{gkss26}, which recovers the ordinary Ritz values
on the same Krylov subspace in exact arithmetic.
The analysis thus helps explain the additional iterations that
sketched extraction can require to reach a prescribed accuracy.

\appendix
\section{A sharp deterministic bound on \texorpdfstring{$\|D_\Theta\|_2$}{the spectral norm of the sketch coupling matrix}}
\label{app.ose}

Under the subspace embedding assumption~\eqref{eq:OSE}, we bound
$\|D_\Theta\|_2$ and show that the bound is attained.

\begin{proposition}
\label{prop:ose_bound}
If \eqref{eq:OSE} holds, then
\begin{equation}\label{eq:sharp_ose}
\|D_\Theta\|_2
\leq
\frac{\varepsilon}{\sqrt{1-\varepsilon^2}}.
\end{equation}
Consequently, for every $x\in\mathbb C^k$,
\begin{equation}\label{eq.deterministic_bnd}
 \|(B_\Theta-B)x\|_2
\leq
\frac{\varepsilon}{\sqrt{1-\varepsilon^2}}
\|Rx\|_2.
   \end{equation}
\end{proposition}
\begin{proof}
Fix $y\in\C^p$ and set
\[
u=-QD_\Theta y,
\qquad
v=Q_\perp y.
\]
Then $u\perp v$.  The least-squares normal equations defining
$D_\Theta$ give
\[
(\Theta Q)^*\Theta(Q_\perp y-QD_\Theta y)=0.
\]
Since $u\in\range(Q)$, this implies
$(\Theta u)^*\Theta(u+v)=0$.
The embedding condition~\eqref{eq:OSE} implies the inner-product estimate
\[
|\langle\Theta x,\Theta z\rangle-\langle x,z\rangle|
\le\varepsilon\|x\|_2\|z\|_2
\]
for vectors in the joint space.  Therefore
\[
\|u\|_2^2
=|\langle u,u+v\rangle|
\le
\varepsilon\|u\|_2\|u+v\|_2
=
\varepsilon\|u\|_2
\sqrt{\|u\|_2^2+\|v\|_2^2}.
\]
After cancellation and rearrangement,
\[
\|D_\Theta y\|_2=\|u\|_2
\le
\frac{\varepsilon}{\sqrt{1-\varepsilon^2}}\|y\|_2.
\]
Taking the supremum over $y$ gives \eqref{eq:sharp_ose}, and
\eqref{eq.deterministic_bnd} follows from
\eqref{eq:intro_factorization} and $\|Cx\|_2=\|Rx\|_2$ by
\eqref{eq:orthogonal_split}.

For sharpness, take $Q=e_1$, $Q_\perp=e_2$, and prescribe the sketched Gram
matrix on their span as
\[
M_\varepsilon=
\begin{bmatrix}
1-\varepsilon^2&\varepsilon\sqrt{1-\varepsilon^2}\\
\varepsilon\sqrt{1-\varepsilon^2}&1+\varepsilon^2
\end{bmatrix}.
\]
Its eigenvalues are $1\pm\varepsilon$, while
$D_\Theta=\varepsilon/\sqrt{1-\varepsilon^2}$.
Thus the bound \eqref{eq:sharp_ose} is attained.
\end{proof}
Taking $x=x_i$ in \eqref{eq.deterministic_bnd} and using
$h_i=y_i^*(B_\Theta-B)x_i$ and $\|y_i\|_2=\kappa(\theta_i)$ gives
\[
  |h_i|\le
  \frac{\varepsilon}{\sqrt{1-\varepsilon^2}}\,
  \kappa(\theta_i)\,\|Rx_i\|_2.
\]

\section{Complex Gaussian sketched least squares}
\label{app:complex_gaussian}
We give the complex analogue of the Gaussian complete-sketch
least-squares result of Ahfock, Astle and
Richardson~\cite[Thm.~1]{aar21}.
We write
\[
z\sim\CStudent{p}(\mu,\Sigma,\nu)
\]
if $z$ has a complex multivariate Student distribution with location
$\mu\in\C^p$, Hermitian positive definite scale matrix
$\Sigma\in\C^{p\times p}$, and $\nu>0$ degrees of freedom. We use
the density
\begin{equation}
f(z)
=
\frac{\Gamma(\nu+p)}
     {\pi^p\Gamma(\nu)\nu^p\det(\Sigma)}
\left(
1+\frac{1}{\nu}
(z-\mu)^*\Sigma^{-1}(z-\mu)
\right)^{-(\nu+p)}.
\label{eq:complex_student_density}
\end{equation}
Equivalently,
\begin{equation}
z\overset{d}{=}
\mu+\sqrt{\frac{\nu}{V}}\,Lw,
\qquad
LL^*=\Sigma,
\label{eq:complex_student_representation}
\end{equation}
where
\[
w\sim\CNp(0,I_p),
\qquad
V\sim\operatorname{Gamma}(\nu,1),
\]
and $w$ and $V$ are independent. Here
$\operatorname{Gamma}(\nu,1)$ denotes the gamma distribution with
shape $\nu$ and rate $1$.

Let $X\in\C^{n\times p}$ have full column rank and let
$y\in\C^n$.  Define
\begin{equation}
\beta_F=(X^*X)^{-1}X^*y,
\qquad
r_F=y-X\beta_F.
\label{eq:complex_full_ls}
\end{equation}
Let
\[
S=\frac{1}{\sqrt{k}}G,
\qquad
G\in\C^{k\times n},
\qquad
G_{ij}\overset{\rm iid}{\sim}\CN(0,1),
\qquad k\ge p,
\]
and set
\[
\widetilde X=SX,
\qquad
\widetilde y=Sy.
\]
Since $\widetilde X$ has full column rank with probability one, the
complete-sketch least-squares solution
\begin{equation}
\beta_S
=
(\widetilde X^*\widetilde X)^{-1}
\widetilde X^*\widetilde y
\label{eq:complex_complete_sketch}
\end{equation}
is well defined with probability one.

\begin{theorem}
\label{thm:complex_complete_sketch}
If $r_F=0$, then $\beta_S=\beta_F$ almost surely. If $r_F\ne0$, then
\begin{equation}
\beta_S\mid \widetilde X,y,X
\sim
\CNp\left(
\beta_F,\,
\frac{\|r_F\|_2^2}{k}
(\widetilde X^*\widetilde X)^{-1}
\right).
\label{eq:complex_conditional_ls}
\end{equation}
Moreover,
\begin{equation}
\beta_S\mid y,X
\sim
\CStudent{p}\left(
\beta_F,\,
\frac{\|r_F\|_2^2}{k-p+1}
(X^*X)^{-1},\,
k-p+1
\right).
\label{eq:complex_marginal_ls}
\end{equation}
\end{theorem}

\begin{proof}
Since $y=X\beta_F+r_F$, we have $\widetilde y=\widetilde X\beta_F+Sr_F$.
If $r_F=0$, then $\widetilde y=\widetilde X\beta_F$ and
\eqref{eq:complex_complete_sketch} gives $\beta_S=\beta_F$ almost surely.
Now suppose that $r_F\ne0$.
For each row $s_j^*$ of $S$, the random vectors $X^*s_j$ and
$r_F^*s_j$ are jointly complex Gaussian, and their cross-covariance
is zero because $X^*r_F=0$.  They are therefore independent.
Consequently, $\widetilde X$ and $Sr_F$ are independent, with
\[
Sr_F\sim
\CNk\left(
0,\frac{\|r_F\|_2^2}{k}I_k
\right).
\]
It follows from \eqref{eq:complex_complete_sketch} that
\[
\beta_S-\beta_F
=
(\widetilde X^*\widetilde X)^{-1}
\widetilde X^*Sr_F,
\]
which gives \eqref{eq:complex_conditional_ls}.

For the marginal distribution, set
$W=\widetilde X^*\widetilde X$ and
$M=X^*X$.
Since the rows of $\widetilde X$ are independent
$\CNp(0,M/k)$ random vectors,
\[
W\sim\CWp\left(k,\frac{M}{k}\right).
\]
Its density is
\begin{equation}
f_W(W)
=
\frac{
 \det(W)^{k-p}
 \exp\{-k\operatorname{tr}(M^{-1}W)\}
}{
 \GammaCp(k)\det(M/k)^k
},
\qquad W>0,
\label{eq:complex_wishart_density}
\end{equation}
where
\[
\GammaCp(k)
=
\pi^{p(p-1)/2}
\prod_{j=1}^p\Gamma(k-j+1)
\]
is the complex multivariate gamma function.
Write $e=\beta_S-\beta_F$.  From
\eqref{eq:complex_conditional_ls}, the conditional density of $e$
given $W$ is
\[
f_{e\mid W}(e\mid W)
=
\frac{k^p\det(W)}
     {\pi^p \|r_F\|_2^{2p}}
\exp\left\{
-\frac{k}{\|r_F\|_2^2}e^*We
\right\}.
\]
Hence
\[
f_e(e)
=
\int_{W>0}
f_{e\mid W}(e\mid W)f_W(W)\,dW.
\]
Combining the two densities gives an integral proportional to
\[
\int_{W>0}
\det(W)^{k-p+1}
\exp\{-\operatorname{tr}(A_eW)\}\,dW,
\]
where
\[
A_e
=
k\left(
M^{-1}
+\frac{ee^*}{\|r_F\|_2^2}
\right).
\]
The defining integral for the complex multivariate gamma function
gives
\[
\int_{W>0}
\det(W)^{k-p+1}
\exp\{-\operatorname{tr}(A_eW)\}\,dW
=
\GammaCp(k+1)
\det(A_e)^{-(k+1)}.
\]
Using the matrix determinant lemma,
\[
\det(A_e)
=
k^p\det(M^{-1})
\left(
1+\frac{e^*Me}{\|r_F\|_2^2}
\right),
\]
and
\[
\frac{\GammaCp(k+1)}
     {\GammaCp(k)}
=
\frac{\Gamma(k+1)}
     {\Gamma(k-p+1)}.
\]
After simplification,
\begin{equation}
f_e(e)
=
\frac{\Gamma(k+1)}
     {\pi^p\Gamma(k-p+1)}
\frac{\det(M)}
     {\|r_F\|_2^{2p}}
\left(
1+\frac{e^*Me}{\|r_F\|_2^2}
\right)^{-(k+1)}.
\label{eq:complex_ls_density}
\end{equation}
Set $\nu=k-p+1$,
$\Sigma=
\frac{\|r_F\|_2^2}{\nu}M^{-1}$.
Then $\nu+p=k+1$ and $\nu^p\det(\Sigma)
=
\|r_F\|_2^{2p}\det(M^{-1})$.
Thus \eqref{eq:complex_ls_density} is the density
\eqref{eq:complex_student_density} with location zero, scale matrix
$\Sigma$, and $\nu=k-p+1$ degrees of freedom.
Since $\beta_S=\beta_F+e$, \eqref{eq:complex_marginal_ls} follows.
\end{proof}

\section{Gaussian probability calculations for Ritz-value localization}
\label{app:localization_probabilities}

We give the two probability calculations used in
\Cref{thm:arnoldi_joint_localization}. Throughout this appendix,
$w$ and $V$ are the independent random variables in
\eqref{eq:arnoldi_joint_gaussian_representation}, and $\nu$ is a
positive integer. In particular, the coordinates of $w$ are
independent standard complex Gaussian variables and $V$ has
shape $\nu$ and rate $1$.

\begin{lemma}
\label{lem:localization_quadratic_probability}
Let $W\in\C^{m\times m}$ be Hermitian positive semidefinite and
let $p_\nu(W)$ be defined by
\eqref{eq:arnoldi_certificate_coefficients}. Then
\begin{equation}
 \PP\{w^*Ww<V\}=p_\nu(W).
 \label{eq:localization_quadratic_probability}
\end{equation}
For fixed $W$, $p_\nu(W)\to1$ as $\nu\to\infty$.
\end{lemma}

\begin{proof}
Let $\mu_1,\ldots,\mu_q$ be the positive eigenvalues of $W$,
counted with multiplicity. Unitary invariance of $w$ gives
\[
 w^*Ww\overset{d}{=}S,\qquad S=\sum_{j=1}^q\mu_jE_j,
\]
where the $E_j$ are independent unit exponential variables,
independent of $V$. If $q=0$, $S=0<V$ almost surely and the
assertion follows. Otherwise, conditioning on $S$ and using
the gamma survival function gives
\begin{equation}
 \PP\{S<V\}
 =\sum_{k=0}^{\nu-1}\E\!\left[e^{-S}\frac{S^k}{k!}\right].
 \label{eq:localization_gamma_survival}
\end{equation}
For $|z|<1$, independence of the $E_j$ gives
\[
 \E[e^{-(1-z)S}]=\prod_{j=1}^q[1+\mu_j(1-z)]^{-1}.
\]
Expanding $e^{zS}$ under the expectation is justified by
$\E[e^{-(1-|z|)S}]\le1$. Comparison with
\eqref{eq:arnoldi_certificate_coefficients} yields
\[
 b_k=\E\!\left[e^{-S}\frac{S^k}{k!}\right]\ge0.
\]
Substitution into \eqref{eq:localization_gamma_survival} proves
\eqref{eq:localization_quadratic_probability}.
Moreover, monotone convergence gives
$\sum_{k=0}^\infty b_k=\E[e^{-S}e^S]=1$, proving the limit.
\end{proof}

\begin{lemma}
\label{lem:localization_shifted_probability}
Fix an index $i$, a scalar $a>0$, and deterministic coefficients
$\alpha_j\in\C$ and $\beta_j\ge0$ for $j\ne i$. Set
\[
 Z=\sum_{j\ne i}\alpha_jw_j,\qquad
 T=\sum_{j\ne i}\beta_j|w_j|,\qquad
 \sigma^2=\sum_{j\ne i}|\alpha_j|^2.
\]
Then
\begin{align}
 \PP\{a|w_i|+T<|\sqrt V-Z|\}
 &\ge\left[
 1-\frac{a^2}{a^2+\sigma^2}
       \left(1+\frac{1}{a^2+\sigma^2}\right)^{-\nu}
       -\frac{1}{a}\sqrt{\frac{\pi}{2\mathrm e}}
          \sum_{j\ne i}\beta_j
 \right]_+.
 \label{eq:localization_shifted_probability}
\end{align}
\end{lemma}

\begin{proof}
Set $Y=|\sqrt V-Z|$ and $F_a(x)=1-\exp(-x^2/a^2)$ for
$x\ge0$. The variable $w_i$ is independent of $(Y,T)$, and
$|w_i|^2$ has the unit exponential distribution. Hence
\[
 \PP\{a|w_i|+T<Y\}=\E F_a((Y-T)_+).
\]
Since
\[
 0\le F_a'(x)=\frac{2x}{a^2}\exp(-x^2/a^2)
 \le\frac{1}{a}\sqrt{\frac{2}{\mathrm e}},\qquad x\ge0,
\]
and $0\le Y-(Y-T)_+\le T$, we obtain
\begin{equation}
 \PP\{a|w_i|+T<Y\}
 \ge\E F_a(Y)-\frac{1}{a}\sqrt{\frac{2}{\mathrm e}}\,\E T.
 \label{eq:localization_lipschitz_probability}
\end{equation}
The complex Gaussian normalization in
\eqref{eq:complex_gaussian_sketch} gives
$\E|w_j|=\sqrt\pi/2$. Therefore
\[
 \frac{1}{a}\sqrt{\frac{2}{\mathrm e}}\,\E T
 =\frac{1}{a}\sqrt{\frac{\pi}{2\mathrm e}}
       \sum_{j\ne i}\beta_j.
\]

The variable $Z$ is independent of $V$ and has distribution
$\mathcal N_{\C}(0,\sigma^2)$. For $\sigma^2>0$, completing
the square in its density gives, for $v>0$,
\begin{align*}
 &\E\!\left[\left.
     \exp\!\left(-\frac{|\sqrt V-Z|^2}{a^2}\right)
     \right|V=v\right]\\
 &\quad=\frac{1}{\pi\sigma^2}
   \int_{\C}\exp\!\left(-\frac{|\sqrt v-z|^2}{a^2}
                              -\frac{|z|^2}{\sigma^2}\right)
                        \dd\Re z\,\dd\Im z\\
 &\quad=\frac{a^2}{a^2+\sigma^2}
          \exp\!\left(-\frac{v}{a^2+\sigma^2}\right).
\end{align*}
For $\sigma^2=0$, $Z=0$ almost surely and the same formula
holds directly. Integration against the gamma density yields
\[
 \E\exp\!\left(-\frac{V}{a^2+\sigma^2}\right)
 =\frac{1}{\Gamma(\nu)}\int_0^\infty
     v^{\nu-1}\exp\!\left[-v\left(1+
                             \frac{1}{a^2+\sigma^2}\right)\right]\dd v
 =\left(1+\frac{1}{a^2+\sigma^2}\right)^{-\nu}.
\]
Consequently,
\[
 \E F_a(Y)
 =1-\frac{a^2}{a^2+\sigma^2}
       \left(1+\frac{1}{a^2+\sigma^2}\right)^{-\nu}.
\]
Substituting into \eqref{eq:localization_lipschitz_probability}
and using nonnegativity of probability proves
\eqref{eq:localization_shifted_probability}.
\end{proof}

\bibliographystyle{abbrv}
\bibliography{strings,RR_bib}

\end{document}